\documentclass[11pt]{amsart}
\usepackage[T1]{fontenc}
\usepackage{lmodern}
\usepackage{amsmath,amssymb,amsthm,mathtools}
\usepackage{tikz-cd}
\usepackage[margin=28mm]{geometry}
\usepackage{microtype}
\usepackage{needspace}
\usepackage[hidelinks]{hyperref}
\hypersetup{pdftitle={Uniform homological stability under perturbations of filter regular sequences},
 pdfsubject={Colon modules, additive perturbation bounds, resolutions, and derived functors},
 pdfkeywords={filter regular sequence, perturbation, Loewy length, colon module, minimal resolution}}
\newtheorem{theorem}{Theorem}[section]
\newtheorem{mainthm}{Theorem}

\newtheorem{lemma}[theorem]{Lemma}
\newtheorem{proposition}[theorem]{Proposition}
\newtheorem*{cohomologystability}{Cohomology stability}
\newtheorem{corollary}[theorem]{Corollary}
\theoremstyle{definition}

\theoremstyle{remark}
\newtheorem{remark}[theorem]{Remark}
\newtheorem{example}[theorem]{Example}
\AddToHook{env/mainthm/begin}{\samepage}
\AddToHook{env/theorem/begin}{\samepage}
\DeclareMathOperator{\Hom}{Hom}
\DeclareMathOperator{\Ext}{Ext}
\DeclareMathOperator{\Tor}{Tor}
\DeclareMathOperator{\Ann}{Ann}
\DeclareMathOperator{\Cone}{Cone}
\DeclareMathOperator{\coker}{coker}
\DeclareMathOperator{\im}{im}
\DeclareMathOperator{\ar}{ar}
\DeclareMathOperator{\gr}{gr}
\DeclareMathOperator{\ini}{in}
\DeclareMathOperator{\lin}{lin}
\DeclareMathOperator{\ld}{ld}
\DeclareMathOperator{\depth}{depth}
\DeclareMathOperator{\pd}{pd}
\newcommand{\mm}{\mathfrak m}
\newcommand{\step}[1]{\smallskip\noindent\textit{Step #1.}\ }
\title[Uniform homological stability]{Uniform homological stability under perturbations
of filter regular sequences}
\author{Van Duc Trung}
\address{Faculty of Mathematics, University of Education, Hue University, Vietnam}
\email{vdtrung@hueuni.edu.vn}
\date{}

\begin{document}
\raggedbottom
\begin{abstract}
Let $M$ be a finite module over a Noetherian local ring and let $J$
be an ideal contained in its maximal ideal. For quotients of $M$ by
$J$-filter regular sequences, we give an explicit perturbation bound
that preserves the entire minimal free resolution modulo any prescribed
power $J^b$. The same bound preserves Tor and Ext in both positions
for every coefficient module annihilated by $J^b$, in all homological
degrees. The bound involves the ordinary sum of the colon Loewy
lengths, in place of the weighted sum in earlier estimates. The proof
uses a homotopy comparison and an isomorphism of the colon modules
of a perturbed pair. We also prove that a cohomology module of a
bounded complex is stable under sufficiently small perturbations
whenever it is annihilated by a power of the adic ideal. Together
with the resolution comparison and local duality, this gives
stability of an individual local cohomology module of the quotient,
without annihilation assumptions in other degrees. The same
cohomology comparison also preserves all positive Koszul homology
modules of filter regular sequences up to isomorphism.
\end{abstract}
\maketitle

\section{Introduction}

One motivation for studying small perturbations in local algebra comes
from approximating formal or analytic equations by polynomial truncations.
Such approximations replace power series by finite algebraic data and
facilitate explicit computations, but their usefulness depends on
controlling the effect of the discarded terms. This issue connects finite
determinacy in singularity theory with approximation methods in
commutative algebra; see \cite{DuarteBetti,QT,ST97}. Stability results
provide conditions under which geometric or algebraic information obtained
from an approximation remains valid for the original local object.

Throughout, $(R,\mm,k)$ is a commutative Noetherian local ring,
$J\subseteq\mm$ is an ideal, and $M$ is a finitely generated
$R$-module. For an integer $N\geq1$, a perturbation of equations
$x_1,\ldots,x_r\in\mm$ has the form
\[
 x_j'=x_j+\varepsilon_j,\qquad \varepsilon_j\in J^N
 \qquad(1\leq j\leq r).
\]
The perturbation is small in the $J$-adic topology when $N$ is
large. We study which invariants of $M/(x_1,\ldots,x_r)M$ remain
unchanged for every such perturbation once $N$ is sufficiently large.
The quotients themselves need not be isomorphic.
These questions have attracted sustained attention in commutative
algebra, leading to a variety of stability results; see, for example,
\cite{HT,MQS,NNQ,QDT,ST96,ST97}.

Eisenbud and Huneke established uniform Artin--Rees bounds for syzygies
under hypotheses on the punctured spectrum \cite[Theorem~3.1]{EH}.
They also proved that, over a Cohen--Macaulay local ring, one
perturbation bound preserves exactness in all positive degrees of a
free resolution, provided the perturbed maps form a complex
\cite[Proposition~2.1]{EH}.

For perturbations of ideals that preserve the Hilbert function, Duarte
\cite[Theorem~3.6]{DuarteBetti} shows that any prescribed finite
segment of a minimal free resolution can be perturbed to a partial
minimal free resolution of the perturbed quotient, provided the
perturbation of the ideal is sufficiently small. For quotients by
$J$-filter regular sequences, the Bass--Betti theorem of
\cite[Theorem~3.6]{Trung} gives a single integer $N$ such that all
perturbations with $\varepsilon_j\in J^N$ preserve every Bass and
Betti number. This raises the question whether one can also
control every differential of the minimal resolution with a single
choice of $N$, even when the resolution is infinite.

We answer this question modulo $J^b$ for each integer $b\geq1$:
one can choose $N$ so that the entire minimal free resolutions of the
original and perturbed quotients are isomorphic as complexes modulo
$J^b$. Here $b$ specifies the precision of the comparison, and an
explicit bound for $N$ specifies how accurately the defining equations
must be known to obtain it. The same $N$ works in all homological
degrees and preserves Tor and Ext for every coefficient module
annihilated by $J^b$.

All resolutions and derived functors are taken over the fixed ring
$R$. For an arbitrary $R$-module $L$, set
\[
 a_J(L)=\inf\{n\geq0:J^nL=0\},\qquad \inf\varnothing=\infty.
\]
Thus $a_J(0)=0$. When $J=\mm$, this is the usual Loewy length.
An element $x\in\mm$
is \emph{$J$-filter regular on $M$} if $a_J(0:_Mx)<\infty$.
A sequence is $J$-filter regular when each element has this property
on the quotient by its predecessors. We use \emph{filter regular}
without a specified ideal to mean $\mm$-filter regular.
Our first main result is the following.

\begin{mainthm}\label{thm:main}
Fix an integer $b\geq1$. Let $x_1,\ldots,x_r\in\mm$ be a
$J$-filter regular sequence on $M$, where $r\geq1$.
There exists an integer $N\geq1$, depending only on
$M,J,x_1,\ldots,x_r$ and $b$, with the following property.
For arbitrary $\varepsilon_j\in J^{N}$, put
\[
 x_j'=x_j+\varepsilon_j,\qquad
 Q=M/(x_1,\ldots,x_r)M,\qquad
 Q'=M/(x_1',\ldots,x_r')M.
\]
Then $x_1',\ldots,x_r'$ is $J$-filter regular on $M$, and:
\begin{enumerate}
\item[(i)] If $(F_\bullet,d)$ is any fixed minimal free resolution of $Q$,
there is a minimal free resolution $(F_\bullet,d')$ of $Q'$ on the same free
modules such that
\[
 (d_i'-d_i)(F_i)\subseteq J^bF_{i-1}\qquad(i\geq1).
\]
Equivalently, the minimal resolutions are isomorphic as complexes
after reduction modulo $J^b$.
\item[(ii)] For every $R$-module $E$ satisfying $J^bE=0$ and
every $i\geq0$, there are $R$-linear isomorphisms
\begin{align*}
 \Ext_R^i(E,Q)&\cong\Ext_R^i(E,Q'),\\
 \Tor_i^R(E,Q)&\cong\Tor_i^R(E,Q').
\end{align*}
\end{enumerate}
No finite generation assumption on $E$ is required. The same $N$
works for all these coefficient modules and in all homological degrees.
\end{mainthm}

An explicit choice of $N$, in terms of colon Loewy lengths and
Artin--Rees numbers, is given in \eqref{eq:sequence-bound} of
Section~\ref{sec:main-proof}, where Theorem~\ref{thm:main} is proved.
For a nonzero coefficient module $E$ with $a_J(E)<\infty$,
one may take $b=a_J(E)$.

The proof begins with the one-element comparison in
Theorem~\ref{thm:one}, obtained from mapping cones.
For Ext and Tor, a resolution of the coefficient module gives
homotopic maps whose mapping cones are isomorphic.
Applying this one-element Ext comparison to a suitable coefficient
module yields the colon-module isomorphism in
Proposition~\ref{prop:pair-rigidity}: for a $J$-filter regular pair
$x,y$ on $M$, the perturbation bound in
\cite[Proposition 3.4]{QT}, in the module form
\cite[Proposition 2.7]{Trung}, already suffices to give
\[
 \frac{x'M:_My}{x'M}\cong\frac{xM:_My}{xM},
 \qquad x'=x+\varepsilon.
\]
These one-element and pair comparisons yield Theorem~\ref{thm:main}
by induction on the length of the sequence. The equality of colon
Loewy lengths prevents their repeated doubling in this induction,
so the bound for $N$ involves their ordinary sum. The same argument also gives invariance of all prefix
colon modules and initial submodules with an explicit bound;
see Corollary~\ref{cor:initial-colon}.
For related results of Tan \cite{Tan} and a comparison of
perturbation bounds, see Remark~\ref{rem:earlier-bounds}.

The reduced minimal resolutions in Theorem~\ref{thm:main}(i) give
the comparison in the other position of Ext,
$\Ext_R^i(Q,E)\cong\Ext_R^i(Q',E)$;
see Corollary~\ref{cor:syzygies}.
Taking $b=2$ identifies the linear parts of the minimal resolutions
and hence preserves linearity defect; see Corollary~\ref{cor:linearity}.
Theorem~\ref{thm:main} also answers, modulo each prescribed power
$J^b$, the question about entire resolutions posed in
\cite[p.~4177]{Trung}. No compatibility between the choices for
different values of $b$ is asserted.
Example~\ref{ex:infinite-pd} exhibits infinite minimal resolutions
in which the perturbation appears in every differential.

Our next two results use a stability theorem for the cohomology of
bounded complexes. After stating his adic comparison theorem, Eisenbud
\cite[p.~62]{Eisenbud} asked whether its associated-graded conclusion
could be replaced by an isomorphism of homology modules.
The following comparison gives such an isomorphism for bounded
complexes over a Noetherian local ring.

\begin{cohomologystability}
Let $(A,\mathfrak n)$ be a Noetherian local ring,
$L\subseteq\mathfrak n$ an ideal, and $(C^\bullet,\delta)$ a
bounded complex of finite $A$-modules. Assume that
$L^bH^q(C^\bullet)=0$ for some integers $b\geq0$ and $q$.
There exists an integer $B\geq1$ such that every complex
$(C^\bullet,\delta')$ on the same modules satisfying
\[
 (\delta'^i-\delta^i)(C^i)\subseteq L^BC^{i+1}
 \qquad(i\in\mathbb Z)
\]
has $H^q(C^\bullet,\delta')\cong H^q(C^\bullet,\delta)$ as
$A$-modules. No annihilation assumption is required in other degrees.
\end{cohomologystability}

An explicit choice of $B$ is given in
Proposition~\ref{prop:isolated-cohomology}. Its proof first identifies
the associated graded modules using the adic spectral sequence,
then corrects cycles to construct an
isomorphism of the cohomology modules themselves.
Neither freeness of the terms nor completeness of $A$ is required.

For local cohomology, Duarte \cite[Theorem 3.4]{DuarteLC} proves stability
through degree $i$ under sufficiently small
Hilbert-function-preserving perturbations of ideals, assuming
finite length in every degree $0,\ldots,i$.
For quotients by $J$-filter regular sequences, the following
theorem requires finite $J$-Loewy length only in the degree
being compared.

\begin{mainthm}
\label{thm:main-local}
Let $x_1,\ldots,x_r$ be a $J$-filter regular sequence
on $M$, where $r\geq1$, and set
\[
 Q=M/(x_1,\ldots,x_r)M.
\]
For each integer $i\geq0$ such that $a_J(H_{\mm}^i(Q))<\infty$,
there exists an integer $N_i\geq1$ such that, for all
$\varepsilon_1,\ldots,\varepsilon_r\in J^{N_i}$,
\[
 H_{\mm}^i\bigl(M/(x_1+\varepsilon_1,\ldots,
                         x_r+\varepsilon_r)M\bigr)
 \cong H_{\mm}^i(Q).
\]
The isomorphisms are $R$-linear. No annihilation assumption is
imposed on $H_{\mm}^j(Q)$ for $j\ne i$.
\end{mainthm}

Theorem~\ref{thm:main-local} is proved, with an explicit choice of $N_i$,
in Theorem~\ref{thm:local-single}. The proof applies
Theorem~\ref{thm:main} over a regular local cover of the completion,
then uses Proposition~\ref{prop:isolated-cohomology} and local duality.
Example~\ref{ex:local-single} has nonzero local cohomology of finite
Loewy length in degree two and infinite length in degree one.

Our third main result applies the same cohomology comparison to the
Koszul complex. For a sequence
$\boldsymbol x=(x_1,\ldots,x_r)$, write
$K_\bullet(\boldsymbol x;M)$ for its Koszul complex with coefficients
in $M$, and $H_i(\boldsymbol x;M)$ for its homology.

\begin{samepage}
\begin{mainthm}\label{thm:main-koszul}
Let $(R,\mm)$ be a Noetherian local ring, let $M$ be a finite
$R$-module, and let $x_1,\ldots,x_r\in\mm$ be a filter regular
sequence on $M$, where $r\geq1$.
There exists an integer $N\geq1$ such that, for every
$\varepsilon_1,\ldots,\varepsilon_r\in\mm^N$, one has
\[
 H_i(x_1+\varepsilon_1,\ldots,x_r+\varepsilon_r;M)
 \cong H_i(x_1,\ldots,x_r;M)\qquad(i\geq1)
\]
as $R$-modules. The same $N$ works in all positive homological
degrees.
\end{mainthm}
\end{samepage}

We prove Theorem~\ref{thm:main-koszul} in
Section~\ref{sec:local-cohomology} by applying
Proposition~\ref{prop:isolated-cohomology} directly to the Koszul
complex. For $M=R$, this strengthens
\cite[Theorem 3.9]{TrungKoszul} by replacing equality of lengths
with isomorphisms of $R$-modules. In particular, the comparison in
degree one does not require $M/(x_1,\ldots,x_r)M$ to have finite length.
Example~\ref{ex:koszul-modules} illustrates the module comparison
when the positive homology is not annihilated by $\mm$ and
the degree-zero homology has infinite length.

\section{Homological comparisons}\label{sec:homological}

We write $C_\bullet$ for a chain complex and $X^\bullet$ for a
cochain complex, with terms $C_i$ and $X^i$, respectively.

For any ideal $L$ and $R$-modules $A,B$, the notation
$L\Hom_R(A,B)$ means the submodule of finite sums
$\sum_j s_jv_j$ with $s_j\in L$ and $v_j\in\Hom_R(A,B)$.
The scalar action is given by $(s_jv_j)(a)=s_jv_j(a)$.

\begin{lemma}\label{lem:homotopy}
Let $R$ be any commutative ring, and let $E,A,B$ be arbitrary
$R$-modules. Let $f,g:A\longrightarrow B$ be injective maps such that
\begin{equation}\label{eq:ann-hom}
 g-f\in\Ann_R(E)\Hom_R(A,B).
\end{equation}
Then, for every $i\geq0$, there are $R$-linear isomorphisms
\begin{align*}
 \Ext_R^i(E,\coker f)&\cong\Ext_R^i(E,\coker g),\\
 \Tor_i^R(E,\coker f)&\cong\Tor_i^R(E,\coker g).
\end{align*}
\end{lemma}

\begin{proof}
Write $g-f=\sum_{j=1}^q s_jv_j$, where $s_jE=0$ and
$v_j\in\Hom_R(A,B)$.
Choose a free resolution $P_\bullet\xrightarrow{\pi}E$.
We regard $P_\bullet$ as a complex concentrated in nonnegative degrees,
with $\partial_0=0$. The free modules $P_n$ may have infinite rank.

For each $j$, multiplication by $s_j$ on $P_\bullet$
is null-homotopic. Explicitly, there are $R$-linear maps
$h_{j,n}:P_n\to P_{n+1}$ such that
\begin{equation}\label{eq:scalar-homotopy}
 s_j\operatorname{id}_{P_n}
 =\partial_{n+1}h_{j,n}+h_{j,n-1}\partial_n\qquad(n\geq0),
\end{equation}
where $h_{j,-1}=0$.

We construct these maps by induction on $n$.
For $n=0$, we have $s_jP_0\subseteq\ker\pi=\im\partial_1$.
Since $P_0$ is free, there exists $h_{j,0}:P_0\to P_1$ with
$\partial_1h_{j,0}=s_j\operatorname{id}_{P_0}$.
Now let $n\geq1$ and suppose the maps have been constructed through
degree $n-1$ so that \eqref{eq:scalar-homotopy} holds in those degrees.
Then
\[
 \partial_n(s_j\operatorname{id}_{P_n}-h_{j,n-1}\partial_n)=0.
\]
By exactness, $\ker\partial_n=\im\partial_{n+1}$.
Since $P_n$ is free, there exists $h_{j,n}:P_n\to P_{n+1}$ with
\[
 \partial_{n+1}h_{j,n}
 =s_j\operatorname{id}_{P_n}-h_{j,n-1}\partial_n.
\]
This is \eqref{eq:scalar-homotopy} in degree $n$, completing the induction.

The dashed arrows in the diagram below
represent this homotopy; the vertical maps are multiplication by $s_j$.
\[
\begin{tikzcd}[column sep=large,row sep=large]
 \cdots \arrow[r]
 & P_2 \arrow[r,"\partial_2"] \arrow[d,"s_j"]
 & P_1 \arrow[r,"\partial_1"] \arrow[d,"s_j"]
       \arrow[dl,dashed,"h_{j,1}"']
 & P_0 \arrow[r] \arrow[d,"s_j"]
       \arrow[dl,dashed,"h_{j,0}"']
 & 0 \\
 \cdots \arrow[r]
 & P_2 \arrow[r,"\partial_2"']
 & P_1 \arrow[r,"\partial_1"']
 & P_0 \arrow[r]
 & 0
\end{tikzcd}
\]

Put $X^n=\Hom_R(P_n,A)$ and $Y^n=\Hom_R(P_n,B)$, with differentials
\[
 d_X^n(\alpha)=\alpha\partial_{n+1},\qquad
 d_Y^n(\beta)=\beta\partial_{n+1}
\]
for $\alpha\in X^n$ and $\beta\in Y^n$.
The maps $f,g$ induce cochain maps $F,G:X^\bullet\to Y^\bullet$. Define
\[
 H^n:X^n\longrightarrow Y^{n-1},\qquad
 H^n(\alpha)=\sum_jv_j\alpha h_{j,n-1}.
\]
For $\alpha\in X^n$, equation~\eqref{eq:scalar-homotopy} gives
\[
 d_Y^{n-1}H^n(\alpha)+H^{n+1}d_X^n(\alpha)
 =\sum_jv_j\alpha(h_{j,n-1}\partial_n+
                       \partial_{n+1}h_{j,n})
 =(G^n-F^n)(\alpha).
\]
Thus
\begin{equation}\label{eq:hom-complex-homotopy}
 G-F=d_YH+Hd_X.
\end{equation}

We use the cochain cone convention
\[
 \Cone(F)^n=Y^n\oplus X^{n+1},\qquad
 D_F^n(\beta,\alpha)=(d_Y^n\beta+F^{n+1}\alpha,-d_X^{n+1}\alpha),
\]
for $\beta\in Y^n$ and $\alpha\in X^{n+1}$.
In particular, $\Cone(F)^{-1}=X^0$.
The cone $\Cone(G)$ is defined similarly, with $F$ replaced by $G$.
The maps
\begin{equation}\label{eq:cone-shear}
 T^n:\Cone(F)^n\longrightarrow\Cone(G)^n,
 \qquad T^n(\beta,\alpha)=(\beta-H^{n+1}\alpha,\alpha)
\end{equation}
are invertible, with inverses $(\beta,\alpha)\mapsto(\beta+H^{n+1}\alpha,\alpha)$.
Moreover, \eqref{eq:hom-complex-homotopy} gives
\[
 D_G^nT^n(\beta,\alpha)
 =\bigl(d_Y^n\beta+F^{n+1}\alpha+H^{n+2}d_X^{n+1}\alpha,-d_X^{n+1}\alpha\bigr)
 =T^{n+1}D_F^n(\beta,\alpha).
\]
Hence $T$ is an isomorphism of complexes.

Let $q_f:B\to\coker f$ be the quotient map. Since every $P_n$
is free, the sequences
\[
 0\longrightarrow X^n\xrightarrow{F^n}Y^n
 \xrightarrow{q_f\circ-}\Hom_R(P_n,\coker f)\longrightarrow0
\]
are exact. The canonical projection
\[
 \rho_f:\Cone(F)\longrightarrow\Hom_R(P_\bullet,\coker f),
 \qquad (\beta,\alpha)\longmapsto q_f\beta
\]
is a quasi-isomorphism by \cite[\S1.5.8]{Weibel}.
The same holds for $g$. It follows that
\[
 \Ext_R^i(E,\coker f)
 \cong H^i(\Cone(F))
 \cong H^i(\Cone(G))
 \cong\Ext_R^i(E,\coker g).
\]

For Tor, set $X_n=P_n\otimes_RA$, $Y_n=P_n\otimes_RB$,
$F_n=\operatorname{id}_{P_n}\otimes f$, and
$G_n=\operatorname{id}_{P_n}\otimes g$. The maps
\[
 H_n:X_n\longrightarrow Y_{n+1},\qquad
 H_n(p\otimes a)=\sum_jh_{j,n}(p)\otimes v_j(a)
\]
satisfy $G-F=\partial_YH+H\partial_X$ by
\eqref{eq:scalar-homotopy}. With
\[
 \Cone(F)_n=Y_n\oplus X_{n-1},\qquad
 D_{F,n}(\beta,\alpha)=(\partial_Y\beta+F_{n-1}\alpha,-\partial_X\alpha),
\]
the maps $T_n(\beta,\alpha)=(\beta-H_{n-1}\alpha,\alpha)$ give an isomorphism
$\Cone(F)\cong\Cone(G)$, by the same homotopy identity.
Since every $P_n$ is flat, the sequence of complexes
\[
 0\longrightarrow X_\bullet\xrightarrow{F}Y_\bullet
 \longrightarrow P_\bullet\otimes_R\coker f\longrightarrow0
\]
is exact. The canonical projection
\[
 \Cone(F)_n\longrightarrow P_n\otimes_R\coker f,
 \qquad(\beta,\alpha)\longmapsto(\operatorname{id}_{P_n}\otimes q_f)(\beta)
\]
is a quasi-isomorphism by \cite[\S1.5.8]{Weibel}.
The same holds for $g$, giving
\[
 \Tor_i^R(E,\coker f)
 \cong H_i(\Cone(F))
 \cong H_i(\Cone(G))
 \cong\Tor_i^R(E,\coker g).
\]
All maps are $R$-linear.
\end{proof}

The isomorphisms in Lemma~\ref{lem:homotopy} depend on the chosen
resolution and homotopies.

For the rest of this section, return to the Noetherian local ring
$(R,\mm)$. A minimal free complex has finite free terms and
differentials with entries in $\mm$.

\begin{lemma}\label{lem:minimal}
Let $Q,Q'$ be finite $R$-modules, and let $L\subseteq\mm$ be an ideal.
Suppose there exist free resolutions $C_\bullet\to Q$ and
$D_\bullet\to Q'$ such that
\[
 C_\bullet\otimes_R R/L\cong D_\bullet\otimes_R R/L
\]
as complexes. Then, for any fixed minimal free resolution
$(F_\bullet,d)$ of $Q$, there exists a minimal free resolution
$(F_\bullet,d')$ of $Q'$ on the same free modules such that
\[
 (d_i'-d_i)(F_i)\subseteq LF_{i-1}\qquad(i\geq1).
\]
\end{lemma}

\begin{proof}
Set $S=R/L$, with maximal ideal $\mathfrak n=\mm/L$ and residue
field $k$. Choose $C_\bullet,D_\bullet$ as in the hypothesis.
Fix a minimal free resolution $(F_\bullet,d)$ of $Q$, and choose
one $(G_\bullet,\partial)$ of $Q'$.
Since $F_\bullet$ and $C_\bullet$ resolve $Q$, while $D_\bullet$ and
$G_\bullet$ resolve $Q'$, the comparison theorem
\cite[Theorem 2.2.6]{Weibel} gives homotopy equivalences
$F_\bullet\simeq C_\bullet$ and $D_\bullet\simeq G_\bullet$.
Tensoring with $S$ preserves the identities defining the homotopies.
Thus
\[
 F_\bullet\otimes_RS\simeq C_\bullet\otimes_RS
 \cong D_\bullet\otimes_RS\simeq G_\bullet\otimes_RS,
\]
where the middle isomorphism is the hypothesis.

Let $\alpha:F_\bullet\otimes_RS\to G_\bullet\otimes_RS$ be a chain
map realizing this homotopy equivalence, and let $\beta$ be a
homotopy inverse. Thus $\beta\alpha$ and $\alpha\beta$ are chain
homotopic to the respective identity maps.
Both reduced complexes are minimal over $S$, so their differential
matrices have entries in $\mathfrak n$. After tensoring with $k$
over $S$, all differentials vanish, and the homotopy inverse
identities become
\[
 (\beta_i\otimes_S k)(\alpha_i\otimes_S k)=\operatorname{id},\qquad
 (\alpha_i\otimes_S k)(\beta_i\otimes_S k)=\operatorname{id}.
\]
Consequently, $F_i$ and $G_i$ have the same finite rank for each $i$.
The matrix of $\alpha_i$ is square and invertible modulo
$\mathfrak n$, so its determinant is a unit in $S$.
Hence each $\alpha_i$ is an isomorphism, and $\alpha$ is an
isomorphism of complexes.
Notice that the reduced complexes need not be exact over $S$.

Choose bases and, for each $i\geq0$, lift the matrix of $\alpha_i$
to an $R$-linear map $U_i:F_i\to G_i$.
Its reduction modulo $\mm$ is invertible, so its determinant is a
unit and $U_i$ is an isomorphism. Let a bar denote reduction modulo
$L$, so that $\overline{U_i}=\alpha_i$. Since $\alpha$ is a chain map,
\[
 \overline{\partial_i}\alpha_i
 =\alpha_{i-1}\overline{d_i}\qquad(i\geq1).
\]
Transport the differential of $G_\bullet$ to $F_\bullet$ by setting
\[
 d_i'=U_{i-1}^{-1}\partial_iU_i\qquad(i\geq1).
\]
For $i\geq2$, we have
\[
 d_{i-1}'d_i'
 =U_{i-2}^{-1}\partial_{i-1}\partial_iU_i=0,
\]
so $d'$ defines a differential on $F_\bullet$. Moreover,
\[
 \overline{d_i'}
 =\alpha_{i-1}^{-1}\overline{\partial_i}\alpha_i
 =\overline{d_i}.
\]
Let $\eta:G_0\to Q'$ be the augmentation of $G_\bullet$,
and set $\eta'=\eta U_0:F_0\to Q'$.
The maps $U_i$, together with $\operatorname{id}_{Q'}$, give an
isomorphism of the augmented complexes. Hence
$(F_\bullet,d')\xrightarrow{\eta'}Q'$ is a free resolution.
The congruence above gives
$(d_i'-d_i)(F_i)\subseteq LF_{i-1}$, and
\[
 d_i'(F_i)\subseteq d_i(F_i)+LF_{i-1}
 \subseteq\mm F_{i-1}\qquad(i\geq1).
\]
Thus this resolution is minimal.
\end{proof}

\begin{lemma}\label{lem:free-cones}
Let $A,B$ be finite $R$-modules, let $L\subseteq\mm$, and let
$f,g:A\to B$ be injective. If
\[
 g-f\in L\Hom_R(A,B),
\]
then the minimal free resolutions of $\coker f$ and $\coker g$
are isomorphic modulo $L$.
\end{lemma}

\begin{proof}
Write $g-f=\sum_j s_jv_j$ with $s_j\in L$ and
$v_j\in\Hom_R(A,B)$. Choose free resolutions
$P_\bullet\to A$ and $T_\bullet\to B$, with finite terms. Lift $f$
and the maps $v_j$ to chain maps $\Phi,V_j:P_\bullet\to T_\bullet$.
Then
\[
 \Psi=\Phi+\sum_j s_jV_j
\]
lifts $g$.

The mapping-cone long exact sequence
\cite[\S1.5.2 and Lemma 1.5.3]{Weibel} gives
\[
 \cdots\longrightarrow H_i(P_\bullet)
 \xrightarrow{H_i(\Phi)}H_i(T_\bullet)
 \longrightarrow H_i(\Cone(\Phi))
 \longrightarrow H_{i-1}(P_\bullet)
 \longrightarrow\cdots.
\]
Since $P_\bullet$ and $T_\bullet$ are resolutions of $A$ and $B$,
respectively, their homology vanishes in positive degrees. Hence
\[
 H_i(\Cone(\Phi))=0\qquad(i\geq2).
\]
Moreover, since $\Phi$ lifts $f$, the map $H_0(\Phi)$ identifies
with $f:A\to B$. The remaining part of the long exact sequence
is therefore
\[
 0\longrightarrow H_1(\Cone(\Phi))
 \longrightarrow A\xrightarrow{f}B
 \longrightarrow H_0(\Cone(\Phi))\longrightarrow0.
\]
The injectivity of $f$ now yields
\[
 H_1(\Cone(\Phi))=0,\qquad
 H_0(\Cone(\Phi))\cong\coker f.
\]
Thus $\Cone(\Phi)$, whose terms are free, is a free resolution
of $\coker f$, with the natural augmentation
$T_0\to B\to\coker f$.
The same argument applied to $\Psi$ and the injective map $g$
shows that $\Cone(\Psi)$ is a free resolution of $\coker g$.

In degree $i\geq0$, both cones have module $T_i\oplus P_{i-1}$,
with $P_{-1}=0$. For $i\geq1$, their differential matrices are
\[
 \begin{pmatrix}d_i^T&\Phi_{i-1}\\0&-d_{i-1}^P\end{pmatrix},
 \qquad
 \begin{pmatrix}d_i^T&\Psi_{i-1}\\0&-d_{i-1}^P\end{pmatrix}.
\]
The difference between the differential matrices of $\Cone(\Psi)$
and $\Cone(\Phi)$ is
\[
 \begin{pmatrix}
 0&\Psi_{i-1}-\Phi_{i-1}\\0&0
 \end{pmatrix}
 =\sum_j s_j
 \begin{pmatrix}
 0&(V_j)_{i-1}\\0&0
 \end{pmatrix}.
\]
Since each $s_j$ belongs to $L$, every entry of this difference
lies in $L$. Thus, after reduction modulo $L$, the two cones have
the same modules and the same differentials. The identity maps on
their common modules therefore give an isomorphism of complexes
\[
 \Cone(\Phi)\otimes_R R/L\cong\Cone(\Psi)\otimes_R R/L.
\]
These cones are free resolutions of $\coker f$ and $\coker g$,
respectively, so Lemma~\ref{lem:minimal} applies. For any fixed
minimal free resolution $(F_\bullet,d)$ of $\coker f$, it provides
a minimal free resolution $(F_\bullet,d')$ of $\coker g$ satisfying
\[
 (d_i'-d_i)(F_i)\subseteq LF_{i-1}\qquad(i\geq1).
\]
Consequently, these minimal free resolutions become isomorphic
as complexes after reduction modulo $L$, proving the assertion.
\end{proof}

\begin{remark}\label{rem:two-roles}
The two comparisons apply without a finite projective dimension
hypothesis. Lemma~\ref{lem:homotopy} compares $\Ext_R(E,-)$
and $\Tor^R(E,-)$, whereas Lemma~\ref{lem:free-cones} compares
reduced minimal resolutions and hence $\Ext_R(-,E)$ for
coefficients killed by $L$.
\end{remark}

\section{Proof of Theorem A}\label{sec:main-proof}

We first establish a one-element comparison and use it to prove
stability of colon modules. We then complete the proof by induction
on the length of the sequence.

For $U\subseteq M$, its Artin--Rees number $\ar_J(U;M)$ is the
least integer $c\geq0$ such that
\[
 U\cap J^nM=J^{n-c}(U\cap J^cM)\qquad(n\geq c).
\]
Its initial submodule with respect to the $J$-adic filtration is
\[
 \ini_J(U;M)
 =\bigoplus_{n\geq0}
   \frac{(U\cap J^nM)+J^{n+1}M}{J^{n+1}M}
 \ \subseteq\ \gr_J(M).
\]

\Needspace{24\baselineskip}
\subsection{One-element comparison}\label{sec:one-element}

We begin with a single filter regular element.

\begin{theorem}\label{thm:one}
Let $(R,\mm)$ be a commutative Noetherian local ring,
$J\subseteq\mm$ an ideal, and $M$ a finitely generated $R$-module.
Let $x\in\mm$ be $J$-filter regular on $M$, and put
\[
 a=a_J(0:_Mx),\qquad c=\ar_J(xM;M).
\]
Fix an integer $b\geq1$, and set
\[
 N=\max\{a+b,c+1\}.
\]
For every $\varepsilon\in J^N$, put
\[
 x'=x+\varepsilon,\qquad Q=M/xM,\qquad Q'=M/x'M.
\]
Then $x'$ is $J$-filter regular on $M$, and the following hold.
\begin{enumerate}
\item[(i)] For any fixed minimal free resolution $(F_\bullet,d)$ of $Q$,
there is a minimal free resolution $(F_\bullet,d')$ of $Q'$ on the same
free modules such that
\[
 (d_i'-d_i)(F_i)\subseteq J^bF_{i-1}\qquad(i\geq1).
\]
Equivalently, the two minimal free resolutions become isomorphic
as complexes after reduction modulo $J^b$.
\item[(ii)] For every $R$-module $E$ with $J^bE=0$ and every $i\geq0$,
there are $R$-linear isomorphisms
\begin{align*}
 \Ext_R^i(E,Q)&\cong\Ext_R^i(E,Q'),\\
 \Tor_i^R(E,Q)&\cong\Tor_i^R(E,Q').
\end{align*}
\end{enumerate}
No finite generation assumption on $E$ is required. The exponent
$N$ works simultaneously in every homological degree and for
every coefficient module annihilated by $J^b$.
\end{theorem}

\begin{proof}
By \cite[Proposition 2.5]{Trung},
$K:=0:_Mx=0:_Mx'$. In particular, $x'$ is $J$-filter regular
on $M$. Put $A=M/K$. The maps
\[
 f,g:A\longrightarrow M,\qquad
 f(\overline m)=xm,\qquad g(\overline m)=x'm
\]
are well defined and injective. Their cokernels are $Q$ and $Q'$.

Since $\varepsilon\in J^{a+b}$, choose a finite expression
\[
 \varepsilon=\sum_j s_jt_j,\qquad s_j\in J^b,\quad t_j\in J^a.
\]
Every $t_j$ kills $K$, hence defines a map
$v_j:A\to M$ by $v_j(\overline m)=t_jm$. Consequently,
\begin{equation}\label{eq:key-factorization}
 g-f=\sum_j s_jv_j\in J^b\Hom_R(A,M).
\end{equation}
We may therefore apply the comparisons of Section~\ref{sec:homological}.

Lemma~\ref{lem:free-cones} with $L=J^b$ identifies the minimal
resolutions modulo $J^b$. Lemma~\ref{lem:minimal} realizes the
resolution of $Q'$ on any fixed minimal resolution $(F_\bullet,d)$ of $Q$
with $(d_i'-d_i)(F_i)\subseteq J^bF_{i-1}$, proving (i).
For an $R$-module $E$ with $J^bE=0$, the inclusion
$J^b\subseteq\Ann_R(E)$ and \eqref{eq:key-factorization}
allow us to apply Lemma~\ref{lem:homotopy}. This gives the
Ext and Tor isomorphisms in (ii).
\end{proof}

\subsection{Stability of colon modules}\label{subsec:colon}

We will use the following observation about modules of finite
$J$-Loewy length.

\begin{lemma}\label{lem:truncation}
Let $H$ be any $R$-module with $t=a_J(H)<\infty$. For every
integer $q\geq1$,
\[
 a_J(0:_H J^q)=\min\{q,t\}.
\]
Consequently, if $v\geq0$ and $J^v(0:_H J^{v+1})=0$, then
$J^vH=0$.
\end{lemma}

\begin{proof}
If $q\geq t$, then $0:_H J^q=H$. Suppose $q<t$. The submodule
$L=0:_H J^q$ is killed by $J^q$ and contains $J^{t-q}H$. Thus
\[
 J^{q-1}L\supseteq J^{q-1}J^{t-q}H=J^{t-1}H\ne0.
\]
Its Loewy length is exactly $q$. For the last assertion, the formula
with $q=v+1$ gives $\min\{v+1,t\}\leq v$, hence $t\leq v$.
\end{proof}

\begin{proposition}
\label{prop:pair-rigidity}
Let $x,y$ be a $J$-filter regular sequence on a finite $R$-module
$T$. Put
\[
 u=a_J(0:_Tx),\quad v=a_J((xT:_Ty)/xT),\quad
 c=\ar_J(xT;T),\quad d=\ar_J((x,y)T;T).
\]
Let $\varepsilon\in J^D$, where $D=\max\{u+v,c,d\}+1$, and put
$x'=x+\varepsilon$. Then $x',y$ is $J$-filter regular on $T$,
\[
 0:_Tx'=0:_Tx,\qquad
 \ini_J((x',y)T;T)=\ini_J((x,y)T;T),
\]
and there is an $R$-linear isomorphism
\begin{equation}\label{eq:pair-rigidity}
 \frac{x'T:_Ty}{x'T}\cong\frac{xT:_Ty}{xT}.
\end{equation}
In particular, $a_J((x'T:_Ty)/x'T)=v$, and the Artin--Rees
numbers of $(x',y)T$ and $(x,y)T$ in $T$ are equal.
\end{proposition}

\begin{proof}
Put
\[
 B=(xT:_Ty)/xT,\qquad B'=(x'T:_Ty)/x'T.
\]
Since $D\geq\max\{u,c+1\}$, \cite[Proposition 2.5]{Trung}
gives the literal equality $0:_Tx'=0:_Tx$.
By \cite[Proposition 2.7]{Trung}, which is the module form of
\cite[Proposition 3.4]{QT}, the perturbed pair is $J$-filter regular,
the initial-submodule assertion holds, and
$a_J(B')\leq2v<\infty$. Equal initial submodules have equal
Artin--Rees numbers by \cite[Proposition 2.2]{Trung}.
It remains to identify $B$ and $B'$.

Choose $E=R/\bigl((y)+J^{v+1}\bigr)$. Since $J^{v+1}E=0$ and
\[
 D\geq\max\{u+v+1,c+1\},
\]
Theorem~\ref{thm:one}, applied on $T$ at precision $v+1$, gives
\[
 \Hom_R(E,T/xT)\cong\Hom_R(E,T/x'T).
\]
Using $\Hom_R(R/I,V)\cong0:_V I$ and $J^vB=0$, we have
the natural identifications
\begin{align*}
 \Hom_R(E,T/xT)
   &\cong0:_{T/xT}\bigl((y)+J^{v+1}\bigr)
     =0:_B J^{v+1}=B,\\
 \Hom_R(E,T/x'T)
   &\cong0:_{T/x'T}\bigl((y)+J^{v+1}\bigr)
     =0:_{B'}J^{v+1}.
\end{align*}
Thus the preceding Hom isomorphism gives
\[
 B\cong0:_{B'}J^{v+1}.
\]
Hence $J^v(0:_{B'}J^{v+1})=0$.

The finite Loewy length of $B'$ allows us to apply
Lemma~\ref{lem:truncation}, which yields $J^vB'=0$. Therefore
$0:_{B'}J^{v+1}=B'$, and the preceding isomorphism gives $B\cong B'$.
This also proves the assertion when $v=0$.
\end{proof}

The use of $J^{v+1}$ in the coefficient module is essential:
$J^v(0:_H J^v)=0$ holds for every $H$ and gives no bound on $a_J(H)$.

\subsection{Induction on the length of the sequence}\label{subsec:induction}

Let $x_1,\ldots,x_r\in\mm$ be a $J$-filter regular sequence on $M$,
where $r\geq1$. For $1\leq j\leq r$, put
\begin{equation}\label{eq:sequence-data}
\begin{aligned}
 I_jM&=(x_1,\ldots,x_j)M,\qquad I_0M=0,\\
 a_j&=a_J\bigl((I_{j-1}M:_Mx_j)/I_{j-1}M\bigr),\qquad
 c_j=\ar_J(I_jM;M).
\end{aligned}
\end{equation}
For each integer $b\geq1$, Theorem~\ref{thm:main} holds with the
explicit exponent
\begin{equation}\label{eq:sequence-bound}
 N=\max\{a_1+\cdots+a_r+b,c_1+1,\ldots,c_r+1\}.
\end{equation}

\begin{proof}[Proof of Theorem~\ref{thm:main}]
Fix $b\geq1$ and let $N$ be given by \eqref{eq:sequence-bound}.
For arbitrary $\varepsilon_j\in J^N$, put
\[
 x_j'=x_j+\varepsilon_j,\qquad
 Q=M/(x_1,\ldots,x_r)M,\qquad
 Q'=M/(x_1',\ldots,x_r')M.
\]
We prove the theorem together with the following
assertions for every prefix. Put
$I_j'M=(x_1',\ldots,x_j')M$ and $I_0'M=0$. For $1\leq j\leq r$,
\begin{align}
 \ini_J(I_j'M;M)&=\ini_J(I_jM;M),\label{eq:prefix-initial}\\
 \frac{I_{j-1}'M:_Mx_j'}{I_{j-1}'M}
 &\cong\frac{I_{j-1}M:_Mx_j}{I_{j-1}M}.\label{eq:prefix-colon}
\end{align}
In particular, the prefix Artin--Rees numbers and colon Loewy lengths
will be unchanged. We argue by induction on $r$.
The case $r=1$ follows from Theorem~\ref{thm:one} and
\cite[Proposition 2.5]{Trung}. Suppose $r\geq2$, and set
\[
 T_1=M,\qquad
 T_j=M/(x_2,\ldots,x_j)M\quad(2\leq j\leq r).
\]

For $2\leq j\leq r$, \cite[Lemma 3.5]{Trung} gives
$a_J(0:_{T_j}x_1)\leq a_1+\cdots+a_j$; for $j=1$,
this is an equality by definition.
For $1\leq j<r$, the pair $x_1,x_{j+1}$ is $J$-filter regular on
$T_j$. Its second annihilator has $J$-Loewy length $a_{j+1}$ because
$T_j/x_1T_j=M/I_jM$. The quotient estimate
\cite[Lemma 2.3]{Trung} gives
\[
 \ar_J(x_1T_j;T_j)\leq c_j,\qquad
 \ar_J((x_1,x_{j+1})T_j;T_j)\leq c_{j+1}.
\]
Since $b\geq1$, the definition of $N$ gives
\[
 N\geq\max\{a_1+\cdots+a_{j+1},c_j,c_{j+1}\}+1.
\]
Proposition~\ref{prop:pair-rigidity} applies to $x_1,x_{j+1}$ on
$T_j$ with perturbation $\varepsilon_1$. Together with
\cite[Proposition 2.5]{Trung} on $M$, these applications show that
$x_1',x_2,\ldots,x_r$ is a $J$-filter regular sequence on $M$.
More precisely, put
\[
 \widetilde I_jM=(x_1',x_2,\ldots,x_j)M\quad(1\leq j\leq r),
 \qquad \widetilde I_0M=0.
\]
For $2\leq j\leq r$, apply Proposition~\ref{prop:pair-rigidity}
to the pair $x_1,x_j$ on $T_{j-1}$, with perturbation $\varepsilon_1$.
Under the natural identifications
\[
 T_{j-1}/x_1T_{j-1}\cong M/I_{j-1}M,\qquad
 T_{j-1}/x_1'T_{j-1}\cong M/\widetilde I_{j-1}M,
\]
the resulting isomorphism between the annihilators of $x_j$ gives
\begin{equation}\label{eq:mixed-colon}
 \frac{\widetilde I_{j-1}M:_Mx_j}{\widetilde I_{j-1}M}
 \cong\frac{I_{j-1}M:_Mx_j}{I_{j-1}M}.
\end{equation}
For $j=1$, the corresponding assertion is the literal equality
$0:_Mx_1'=0:_Mx_1$. In particular,
\begin{equation}\label{eq:new-a}
 a_J\!\left(
 \frac{\widetilde I_jM:_Mx_{j+1}}{\widetilde I_jM}\right)=a_{j+1}
 \quad(1\leq j<r).
\end{equation}
For every $1\leq j<r$, Proposition~\ref{prop:pair-rigidity},
applied to the pair $x_1,x_{j+1}$ on $T_j$ with perturbation
$\varepsilon_1$, also gives
\[
 \ini_J((x_1',x_{j+1})T_j;T_j)
 =\ini_J((x_1,x_{j+1})T_j;T_j)
\]
as submodules of $\gr_J(T_j)$.
Under the quotient map $M\to T_j$, the submodules
$\widetilde I_{j+1}M$ and $I_{j+1}M$ map to
$(x_1',x_{j+1})T_j$ and $(x_1,x_{j+1})T_j$, respectively.
Both submodules of $M$ contain the kernel $(x_2,\ldots,x_j)M$.
Taking inverse images of the displayed initial submodules under
$\gr_J(M)\to\gr_J(T_j)$, as in \cite[Lemma 2.1]{Trung},
therefore yields
\[
 \ini_J(\widetilde I_{j+1}M;M)=\ini_J(I_{j+1}M;M).
\]
The one-element case also gives equality for the prefix of length
one. Thus, for every $1\leq j\leq r$,
\begin{equation}\label{eq:new-c}
 \ini_J(\widetilde I_jM;M)=\ini_J(I_jM;M),\qquad
 \ar_J(\widetilde I_jM;M)=c_j,
\end{equation}
where the Artin--Rees equality follows from
\cite[Proposition 2.2]{Trung}.

Set $Q_1=M/(x_1',x_2,\ldots,x_r)M$.
On $T_r$ we have
\[
 a_J(0:_{T_r}x_1)\leq a_1+\cdots+a_r,
 \qquad \ar_J(x_1T_r;T_r)\leq c_r.
\]
Theorem~\ref{thm:one} applies to $x_1$ on $T_r$ at precision $b$.
It compares the minimal resolutions of $Q$ and $Q_1$ modulo $J^b$
and gives
\[
 \Ext_R^i(E,Q)\cong\Ext_R^i(E,Q_1),\qquad
 \Tor_i^R(E,Q)\cong\Tor_i^R(E,Q_1)
\]
for every $R$-module $E$ with $J^bE=0$ and every $i\geq0$.

Let $M'=M/x_1'M$. By \eqref{eq:new-a}, the sequence
$x_2,\ldots,x_r$ is $J$-filter regular on $M'$ with colon Loewy
lengths $a_2,\ldots,a_r$. By \eqref{eq:new-c} and
\cite[Lemma 2.3]{Trung}, the submodules generated by its initial
segments satisfy
\[
 \ar_J((x_2,\ldots,x_{j+1})M';M')\leq c_{j+1}
 \qquad(1\leq j<r).
\]
Consequently, the exponent prescribed by the induction hypothesis
for $x_2,\ldots,x_r$ on $M'$ is at most
\[
 \max\{a_2+\cdots+a_r+b,c_2+1,\ldots,c_r+1\}\leq N.
\]
Since $\varepsilon_2,\ldots,\varepsilon_r\in J^N$, we may apply
the induction hypothesis at precision $b$ to the finite $R$-module
$M'$ and the perturbations $x_j'=x_j+\varepsilon_j$ for
$2\leq j\leq r$. The two quotients in this application are
\[
 M'/(x_2,\ldots,x_r)M'\cong Q_1,\qquad
 M'/(x_2',\ldots,x_r')M'\cong Q'.
\]
All free resolutions and derived functors are still taken over $R$.
The induction hypothesis shows that $x_2',\ldots,x_r'$ is
$J$-filter regular on $M'$. Since $x_1'$ is $J$-filter regular
on $M$, the full sequence $x_1',\ldots,x_r'$ is therefore
$J$-filter regular on $M$.

To prove (i), fix a minimal free resolution $(F_\bullet,d)$ of $Q$.
Theorem~\ref{thm:one}, applied to $x_1$ on $T_r$, gives a minimal
free resolution $(F_\bullet,d^{(1)})$ of $Q_1$ on the same free
modules. Apply part~(i) of the induction hypothesis on $M'$ to
this fixed resolution of $Q_1$. It gives a minimal free resolution
$(F_\bullet,d')$ of $Q'$. The two applications give, for every $i\geq1$,
\[
 (d_i^{(1)}-d_i)(F_i)\subseteq J^bF_{i-1},\qquad
 (d_i'-d_i^{(1)})(F_i)\subseteq J^bF_{i-1}.
\]
Adding these two differential differences proves (i).
For every $R$-module $E$ with $J^bE=0$ and every $i\geq0$,
Theorem~\ref{thm:one} and part~(ii) of the induction hypothesis give
\begin{align*}
 \Ext_R^i(E,Q)&\cong\Ext_R^i(E,Q_1)\cong\Ext_R^i(E,Q'),\\
 \Tor_i^R(E,Q)&\cong\Tor_i^R(E,Q_1)\cong\Tor_i^R(E,Q').
\end{align*}
This proves (ii).

It remains to prove \eqref{eq:prefix-colon} and
\eqref{eq:prefix-initial}. For $2\leq j\leq r$, the colon-module
assertion in the induction hypothesis compares the annihilator of
$x_j'$ in $M'/(I_{j-1}'M/x_1'M)$ with the annihilator of $x_j$ in
$M'/(\widetilde I_{j-1}M/x_1'M)$. Indeed, the denominator submodules
are generated in $M'$ by the preceding elements of
$x_2',\ldots,x_r'$ and $x_2,\ldots,x_r$, respectively; both are
zero when $j=2$. The natural identifications of these quotient
modules with $M/I_{j-1}'M$ and $M/\widetilde I_{j-1}M$ give
\[
 \frac{I_{j-1}'M:_Mx_j'}{I_{j-1}'M}
 \cong
 \frac{\widetilde I_{j-1}M:_Mx_j}{\widetilde I_{j-1}M}.
\]
Composing with \eqref{eq:mixed-colon} proves
\eqref{eq:prefix-colon} for $2\leq j\leq r$.
For $j=1$, this is the equality $0:_Mx_1'=0:_Mx_1$ proved above.

For each $2\leq j\leq r$, the initial-submodule assertion in the
induction hypothesis gives the equality
\[
 \ini_J(I_j'M/x_1'M;M')
 =\ini_J(\widetilde I_jM/x_1'M;M')
\]
in $\gr_J(M')$. Here the two submodules of $M'$ are generated by
$x_2',\ldots,x_j'$ and $x_2,\ldots,x_j$, respectively.
Both $I_j'M$ and $\widetilde I_jM$ contain $x_1'M$.
Taking inverse images under $\gr_J(M)\to\gr_J(M')$, as in
\cite[Lemma 2.1]{Trung}, therefore yields
\[
 \ini_J(I_j'M;M)=\ini_J(\widetilde I_jM;M)
 =\ini_J(I_jM;M),
\]
where the second equality is \eqref{eq:new-c}.
For $j=1$, we have $I_1'M=\widetilde I_1M$, so
\eqref{eq:new-c} already gives \eqref{eq:prefix-initial}.
By \eqref{eq:prefix-colon}, the colon Loewy lengths of the perturbed
sequence are $a_1,\ldots,a_r$. By \eqref{eq:prefix-initial} and
\cite[Proposition 2.2]{Trung}, its prefix Artin--Rees numbers are
$c_1,\ldots,c_r$. This completes the induction.
\end{proof}

\begin{corollary}
\label{cor:initial-colon}
Let $x_1,\ldots,x_r$ be a $J$-filter regular sequence on $M$,
where $r\geq1$. With $I_jM,a_j,c_j$ as in \eqref{eq:sequence-data}, set
\[
 N=\max\{a_1+\cdots+a_r,c_1,\ldots,c_r\}+1.
\]
For arbitrary $\varepsilon_1,\ldots,\varepsilon_r\in J^N$, put
$x_j'=x_j+\varepsilon_j$ and
\[
 I_j'M=(x_1',\ldots,x_j')M\quad(1\leq j\leq r),\qquad I_0'M=0.
\]
Then $x_1',\ldots,x_r'$ is a $J$-filter regular sequence on $M$,
and, for every $1\leq j\leq r$,
\begin{align*}
 \ini_J(I_j'M;M)&=\ini_J(I_jM;M),\\
 \frac{I_{j-1}'M:_Mx_j'}{I_{j-1}'M}
 &\cong\frac{I_{j-1}M:_Mx_j}{I_{j-1}M}.
\end{align*}
Moreover,
\[
 \gr_J(M/I_jM)\cong\gr_J(M/I_j'M)\qquad(1\leq j\leq r)
\]
as graded $\gr_J(R)$-modules, by identifying both with the same
quotient of $\gr_J(M)$. For $M=R$, these identifications are
isomorphisms of graded algebras.
\end{corollary}

\begin{proof}
Apply the prefix assertions established in the proof of
Theorem~\ref{thm:main} with $b=1$ and the exponent
\eqref{eq:sequence-bound}. The equality of initial submodules
identifies both associated graded modules with
$\gr_J(M)/\ini_J(I_jM;M)$, giving the last assertion.
\end{proof}

\begin{remark}\label{rem:uniform}
The exponent in \eqref{eq:sequence-bound} is a sufficient bound;
we do not claim that it is optimal. Example~\ref{ex:loewy} shows
that its dependence on the prescribed Loewy bound cannot be removed.
\end{remark}

\section{Syzygies, numerical invariants, and linearity defect}
\label{sec:applications}

For a finite $R$-module $V$, let
\[
 \cdots\longrightarrow F_2\xrightarrow{d_2}F_1
 \xrightarrow{d_1}F_0\xrightarrow{\varepsilon}V\longrightarrow0
\]
be a minimal free resolution. We write
\[
 \Omega_0^RV=V,\qquad
 \Omega_i^RV=\operatorname{im}(d_i)\quad(i\geq1)
\]
for the syzygy modules of $V$. In particular,
$\Omega_1^RV=\ker\varepsilon$. These modules are determined up to
isomorphism by $V$.

\begin{corollary}
\label{cor:syzygies}
Under Theorem~\ref{thm:main}, fix an isomorphism between the
minimal resolutions modulo $J^b$. For every $R/J^b$-module $E$ and
every $i\geq0$, it induces an $R$-linear isomorphism
\[
 \Ext_R^i(Q,E)\cong\Ext_R^i(Q',E).
\]
These isomorphisms and the Tor isomorphisms in
Theorem~\ref{thm:main}(ii) can be chosen naturally in $E$.
Moreover, for every $i\geq0$,
\[
 \Omega_i^RQ/J^b\Omega_i^RQ
 \cong\Omega_i^RQ'/J^b\Omega_i^RQ'.
\]
\end{corollary}

\begin{proof}
Let $(F_\bullet,d)$ be the chosen minimal free resolution of $Q$, and
set $S=R/J^b$. For an $S$-module $E$, the complexes computing the two
functors can be written as
\begin{align*}
 E\otimes_RF_\bullet&\cong E\otimes_S(F_\bullet\otimes_RS),\\
 \Hom_R(F_\bullet,E)&\cong\Hom_S(F_\bullet\otimes_RS,E).
\end{align*}
The fixed reduced-resolution isomorphism identifies these complexes
naturally in $E$, using its inverse for the contravariant Hom map
when necessary. Finally,
$\Omega_i^RQ\cong\coker(d_{i+1}:F_{i+1}\to F_i)$, also for $i=0$.
Right exactness of reduction modulo $J^b$ proves the syzygy assertion.
\end{proof}

For a finite module $V$, its Bass and Betti numbers at the
maximal ideal are
\[
 \mu_R^i(V)=\dim_k\Ext_R^i(k,V),\qquad
 \beta_i^R(V)=\dim_k\Tor_i^R(k,V).
\]
These are the numerical invariants considered below.

\begin{corollary}\label{cor:bass-betti}
Use the notation of Theorem~\ref{thm:main}, with $a_j,c_j$ as in
\eqref{eq:sequence-data}.
If $\varepsilon_j\in J^N$ for every $j$, where
\[
 N=\max\{a_1+\cdots+a_r,c_1,\ldots,c_r\}+1,
\]
then all Bass and Betti numbers of $Q$ and $Q'$ coincide. For nonzero $M$, one also has
\[
 \depth_RQ=\depth_RQ',\qquad \pd_RQ=\pd_RQ'.
\]
\end{corollary}

\begin{proof}
Use $E=k$ in Theorem~\ref{thm:main} with $b=1$ and the exponent
\eqref{eq:sequence-bound}, and take $k$-dimensions.
The first nonzero $\Ext_R^i(k,Q)$ computes depth,
and the last nonzero term of a minimal free resolution computes
projective dimension, with the usual infinite value allowed.
If $M\ne0$, both quotients are nonzero by Nakayama's lemma.
\end{proof}

Let $(F_\bullet,d)$ be a minimal free resolution of a finite module
$Q$, and put $G=\gr_{\mm}(R)$. The \emph{linear part}
$\lin^RF_\bullet$ is the graded free complex with terms
\[
 (\lin^RF_\bullet)_i\cong G(-i)\otimes_k(F_i/\mm F_i),
\]
whose differential matrices consist of the images of the entries of
$d_i$ in $\mm/\mm^2$. Its homology defines the linearity defect
\[
 \ld_RQ=\sup\{i:H_i(\lin^RF_\bullet)\ne0\}.
\]
We use $\ld_R0=-\infty$. A nonzero module is Koszul when its
linearity defect is zero; see \cite{IR}.

\enlargethispage{\baselineskip}
\begin{samepage}
\begin{corollary}\label{cor:linearity}
Use the notation of Theorem~\ref{thm:main}, with $a_j,c_j$ as in
\eqref{eq:sequence-data}. Set
\[
 N=\max\{a_1+\cdots+a_r+2,c_1+1,\ldots,c_r+1\}.
\]
If $\varepsilon_j\in J^{N}$ for all $j$, then the minimal free
resolutions $F_\bullet$ and $F'_\bullet$ of $Q$ and $Q'$, respectively,
satisfy
\[
 \lin^RF_\bullet\cong\lin^RF'_\bullet,\qquad \ld_RQ=\ld_RQ',
\]
including infinite linearity defect. For every $i\geq0$,
\[
 \ld_R(\Omega_i^RQ)=\ld_R(\Omega_i^RQ').
\]
Thus corresponding nonzero syzygies are Koszul in exactly the same
degrees.
\end{corollary}
\end{samepage}

\begin{proof}
Apply Theorem~\ref{thm:main} with $b=2$ and the exponent
\eqref{eq:sequence-bound}. Realize both
resolutions on the same free modules with
$d_i'-d_i\in J^2\Hom_R(F_i,F_{i-1})$.
Because $J^2\subseteq\mm^2$, corresponding entries have the same
images in $\mm/\mm^2$. The linear complexes are therefore
isomorphic. Their homology is isomorphic in every degree, which
proves equality of linearity defects. The tails of the minimal
resolutions resolve the corresponding syzygies. Applying the same
argument to each tail proves the last assertion.
\end{proof}

\begin{remark}
For $M=R$ and $I=(x_1,\ldots,x_r)$, this is a statement about
$\ld_R(R/I)$. The linearity defect $\ld_{R/I}(k)$ uses a resolution
over a different ring and is not covered by the corollary.
\end{remark}

\section{Koszul homology and local cohomology under perturbations}
\label{sec:local-cohomology}

We first prove a comparison result for one cohomology module of a
bounded complex. Eisenbud's adic comparison theorem
\cite[Main Theorem, part (2)]{Eisenbud} identifies associated graded
homology under annihilation assumptions in two consecutive degrees;
see also \cite[Theorem 2.4(ii)]{DuarteBetti}. Here an assumption in a
single degree suffices. The proof uses the graded torsion of the
next cohomology module to rule out late differentials, followed by
an explicit correction of cycles. We then apply this comparison
directly to Koszul complexes to prove Theorem~\ref{thm:main-koszul},
before using local duality to prove
Theorem~\ref{thm:main-local}.

\begin{samepage}
\begin{proposition}[Stability of an individual cohomology module]
\label{prop:isolated-cohomology}
Let $(A,\mathfrak n)$ be a Noetherian local ring,
$L\subseteq\mathfrak n$ an ideal, and $C^\bullet$ a bounded
complex of finite $A$-modules with differentials $\delta^i$.
For $i\in\mathbb Z$, write $H^i=H^i(C^\bullet)$, and set,
for $p\geq0$,
\[
 Z^i=\ker\delta^i,\qquad B^i=\im\delta^{i-1},\qquad
 \mathcal F^pH^i=\frac{(Z^i\cap L^pC^i)+B^i}{B^i}.
\]
Let $G=\gr_L(A)$, $G_+=\bigoplus_{p>0}G_p$, and write
\[
 \mathcal H^i=\gr_{\mathcal F}H^i
 =\bigoplus_{p\geq0}\frac{\mathcal F^pH^i}{\mathcal F^{p+1}H^i}.
\]
For each integer $q$ such that $a_L(H^q)<\infty$, set
\[
 b=a_L(H^q),\qquad c=\ar_L(Z^q;C^q),\qquad
 d=\max_{i=q,q+1,q+2}\ar_L(B^i;C^i).
\]
Choose an integer $t\geq0$ such that
\[
 [\Gamma_{G_+}(\mathcal H^{q+1})]_p=0\qquad(p\geq t),
 \quad
 \Gamma_{G_+}(V)=\{v\in V:G_+^nv=0\text{ for some }n\}.
\]
Such a $t$ always exists; if the torsion submodule is zero,
one may take $t=0$. Put
\begin{equation}\label{eq:isolated-precision}
 B=2+\max\{b+c+d,t\}.
\end{equation}
If $C'^\bullet$ is a complex on the same modules with
\[
 (\delta'^i-\delta^i)(C^i)\subseteq L^BC^{i+1}
 \qquad(i\in\mathbb Z),
\]
then
\[
 H^q(C'^\bullet)\cong H^q(C^\bullet)
\]
as $A$-modules. No annihilation assumption is imposed in any
other degree, or on the cohomology of $C'^\bullet$.
Zero terms outside the complex have Artin--Rees number zero.
\end{proposition}
\end{samepage}

\begin{proof}
For $i\in\mathbb Z$, write $H'^i=H^i(C'^\bullet)$, and define
\begin{align*}
 Z'^i&=\ker\delta'^i,\qquad B'^i=\im\delta'^{i-1},\\
 \mathcal F'^pH'^i
 &=\frac{(Z'^i\cap L^pC^i)+B'^i}{B'^i}\qquad(p\geq0),\\
 \mathcal H'^i&=\gr_{\mathcal F'}H'^i.
\end{align*}

Put $h=b+c$. Steps~1--3 establish the two facts needed in
Step~4: both filtrations on $H^q$ and $H'^q$ vanish at step $h$,
and their associated graded modules are canonically isomorphic
via initial forms of cycles. Step~4 constructs a filtered map
inducing this graded isomorphism.

\step{1}\textit{Bounds for the filtrations and graded torsion.}\par
\nopagebreak[4]\noindent
The filtrations $\mathcal F$ and $\mathcal F'$ are induced by
the inclusions $H^i\subseteq C^i/B^i$ and
$H'^i\subseteq C^i/B'^i$; they need not be the $L$-adic
filtrations on the cohomology modules themselves.
They are good by Artin--Rees and separated by the Krull
intersection theorem on these quotient modules.
In particular, $\mathcal H^{q+1}$ is a finite graded $G$-module.
Its $G_+$-torsion is finitely generated and annihilated by a
fixed power of $G_+$. Since $G$ is generated over $G_0$ in
degree one, this torsion vanishes in sufficiently large degrees,
which proves the existence of $t$.

Artin--Rees and $L^bH^q=0$ give
\[
 Z^q\cap L^hC^q\subseteq L^bZ^q\subseteq B^q,
 \qquad \mathcal F^hH^q=0.
\]
Consequently $[\mathcal H^q]_p=0$ for $p\geq h$.
The same annihilation assumption gives $G_+^b\mathcal H^q=0$.

\step{2}\textit{Identification of the two relevant rows on a common page.}\par
\nopagebreak[4]\noindent
Consider the spectral sequence associated with the $L$-adic
filtration on $C^\bullet$; see \cite[Construction~5.4.6]{Weibel}
for the construction. For $r\geq0$, write $E_r^{i,p}$ for
its term on page $r$, where $i$ is the cohomological degree
in $C^\bullet$ and $p$ is the filtration degree.
With this indexing,
\[
 E_0^{i,p}=L^pC^i/L^{p+1}C^i,\qquad
 d_r:E_r^{i,p}\longrightarrow E_r^{i+1,p+r}.
\]
Terms with $p<0$ are zero, and $L^pC^i=C^i$ for $p\leq0$.
For $i,p\in\mathbb Z$ and $r\geq0$, put
\[
 \mathcal Z_r^{i,p}
 =\{z\in L^pC^i:\delta^iz\in L^{p+r}C^{i+1}\}.
\]
For $r\geq1$ and $p\geq0$, the usual description is
\[
 E_r^{i,p}\cong
 \frac{\mathcal Z_r^{i,p}}
 {\mathcal Z_{r-1}^{i,p+1}
  +\delta^{i-1}(\mathcal Z_{r-1}^{i-1,p-r+1})}.
\]
The definitions give
\begin{align*}
 \mathcal Z_r^{i,p}\cap L^{p+1}C^i
   &=\mathcal Z_{r-1}^{i,p+1},\\
 \delta^{i-1}(\mathcal Z_{r-1}^{i-1,p-r+1})
   &=L^pC^i\cap\delta^{i-1}(L^{p-r+1}C^{i-1}).
\end{align*}
Projection onto $L^pC^i/L^{p+1}C^i$ therefore identifies
this quotient with the following one, which we use for $E_r^{i,p}$:
\begin{equation}\label{eq:isolated-page}
 E_r^{i,p}=
 \frac{\mathcal Z_r^{i,p}+L^{p+1}C^i}
 {(L^pC^i\cap\delta^{i-1}(L^{p-r+1}C^{i-1}))
       +L^{p+1}C^i},
 \qquad d_r([z])=[\delta^iz].
\end{equation}
Each row $E_r^{i,\bullet}=\bigoplus_{p\geq0}E_r^{i,p}$
is a graded $G$-module, and $d_r$ is $G$-linear of
filtration degree $r$. Indeed, for $i\in\mathbb Z$,
$r\geq1$, $p,s\geq0$, $a\in L^s$, and
$z\in\mathcal Z_r^{i,p}$, let $\bar a$ be the class of $a$
in $G_s=L^s/L^{s+1}$. Then
\[
 d_r(\bar a[z])=[\delta^i(az)]
   =[a\delta^iz]=\bar a\,d_r([z])
   \in E_r^{i+1,p+s+r}.
\]
The next page is the cohomology of $E_r$ with respect to
$d_r$; explicitly,
\[
 E_{r+1}^{i,p}
 =\frac{\ker\!\left(d_r:E_r^{i,p}\longrightarrow E_r^{i+1,p+r}\right)}
 {\im\!\left(d_r:E_r^{i-1,p-r}\longrightarrow E_r^{i,p}\right)}.
\]
The image in the denominator lies in the kernel in the
numerator because $d_r^2=0$.

Apply the same construction to $C'^\bullet$, with the same
$L$-adic filtrations on the common modules $C^i$.
Denote its pages and differentials by $E_r'^{i,p}$ and $d'_r$,
respectively. The preceding formulas apply with $\delta$
replaced by $\delta'$.

\Needspace{9\baselineskip}
We need two consequences of this description.
First, fix $i\in\mathbb Z$. If
\[
 r>\max\{\ar_L(B^i;C^i),\ar_L(B^{i+1};C^{i+1})\},
\]
then $E_r^{i,\bullet}\cong\mathcal H^i$ canonically, and this row
remains unchanged on all later pages.
Indeed, put $u_i=\ar_L(B^{i+1};C^{i+1})$.
For $p\geq0$ and $z\in\mathcal Z_r^{i,p}$, Artin--Rees gives
\[
 \delta^iz\in L^{p+r}C^{i+1}\cap B^{i+1}
 \subseteq\delta^i(L^{p+r-u_i}C^i).
\]
Choose $w\in L^{p+r-u_i}C^i\subseteq L^{p+1}C^i$ such that
$\delta^iw=\delta^iz$. Then $z-w\in Z^i\cap L^pC^i$ has
the same initial form as $z$.
Artin--Rees for $B^i$ also gives
\[
 L^pC^i\cap\delta^{i-1}(L^{p-r+1}C^{i-1})
 =L^pC^i\cap B^i.
\]
When $p-r+1\leq0$, this equality follows directly from our
convention. If $p-r+1>0$, put $v_i=\ar_L(B^i;C^i)$.
Then $p\geq r>v_i$, so Artin--Rees gives
\[
 \begin{aligned}
 B^i\cap L^pC^i
   &\subseteq L^{p-v_i}B^i
     =\delta^{i-1}(L^{p-v_i}C^{i-1})\\
   &\subseteq\delta^{i-1}(L^{p-r+1}C^{i-1}).
 \end{aligned}
\]
The reverse inclusion after intersection with $L^pC^i$ is
immediate. Substituting in \eqref{eq:isolated-page} yields
\[
 E_r^{i,p}
 =\frac{(Z^i\cap L^pC^i)+L^{p+1}C^i}
 {(B^i\cap L^pC^i)+L^{p+1}C^i}
 \cong[\mathcal H^i]_p.
\]
This identification, induced by initial forms of true cycles,
is unchanged on later pages. The same argument applies to
$C'^\bullet$ and identifies its stable rows without a
completeness assumption.

Second, fix $i\in\mathbb Z$, $p\geq0$, and $1\leq r<B$.
We compare $E_r^{i,p}$ and $E_r'^{i,p}$, the terms on page $r$
of the spectral sequences of $C^\bullet$ and $C'^\bullet$,
respectively. For $z\in L^pC^i$, we have
\[
 \delta'^iz-\delta^iz
 \in L^{p+B}C^{i+1}\subseteq L^{p+r}C^{i+1}.
\]
Consequently,
\[
 \mathcal Z_r'^{i,p}
 :=\{z\in L^pC^i:\delta'^iz\in L^{p+r}C^{i+1}\}
 =\mathcal Z_r^{i,p}.
\]
For $y\in L^{p-r+1}C^{i-1}$, we have
\[
 \delta'^{i-1}y-\delta^{i-1}y
 \in L^{B+\max\{p-r+1,0\}}C^i
 \subseteq L^{p+1}C^i.
\]
Thus
\[
 \delta'^{i-1}y\in L^pC^i
 \iff\delta^{i-1}y\in L^pC^i,
\]
and
\[
 \begin{aligned}
 &(L^pC^i\cap\delta'^{i-1}(L^{p-r+1}C^{i-1}))+L^{p+1}C^i\\
 &\qquad=(L^pC^i\cap\delta^{i-1}(L^{p-r+1}C^{i-1}))
          +L^{p+1}C^i.
 \end{aligned}
\]
The numerator and denominator in \eqref{eq:isolated-page}
therefore coincide with their primed versions, giving
\[
 E_r'^{i,p}=E_r^{i,p}
 \qquad(i\in\mathbb Z,\ p\geq0,\ 1\leq r<B).
\]
Finally, for $z\in\mathcal Z_r'^{i,p}=\mathcal Z_r^{i,p}$,
\[
 \delta'^iz-\delta^iz
 \in L^{p+B}C^{i+1}\subseteq L^{p+r+1}C^{i+1}.
\]
Hence, in $E_r'^{i+1,p+r}=E_r^{i+1,p+r}$,
\[
 d'_r([z])=[\delta'^iz]=[\delta^iz]=d_r([z]).
\]

Set
\[
 r_0=1+\max\{d,h,t\}
 \leq1+\max\{d+h,t\}=B-1.
\]
Since $r_0>d$ and $r_0<B$, we obtain
\[
 E_{r_0}'^{i,\bullet}=E_{r_0}^{i,\bullet}\cong\mathcal H^i
 \qquad(i=q,q+1).
\]

\step{3}\textit{Canonical graded comparison and vanishing of the perturbed filtration.}\par
\nopagebreak[4]\noindent
We prove inductively that, for every $r\geq r_0$,
\[
 E_r'^{q,\bullet}\cong\mathcal H^q,\qquad
 E_r'^{q+1,\bullet}\hookrightarrow\mathcal H^{q+1},
\]
where the isomorphism and injection are canonical and graded
$G$-linear.
The case $r=r_0$ is Step~2.
Suppose the assertions hold on page $r$.
By Step~1 and the induction hypothesis,
\[
 E_r'^{q,p}\cong[\mathcal H^q]_p=0
 \qquad(p\geq h).
\]
On the other hand, since $r\geq r_0>h$, we have
\[
 0\leq p<h
 \quad\Longrightarrow\quad p-r<0
 \quad\Longrightarrow\quad E_r'^{q-1,p-r}=0.
\]
Consequently,
\[
 \im\!\left(
 d'_r:E_r'^{q-1,p-r}\longrightarrow E_r'^{q,p}
 \right)=0
 \qquad(p\geq0).
\]
Consider the composite
\[
 E_r'^{q,\bullet}\xrightarrow{d'_r}E_r'^{q+1,\bullet}
 \hookrightarrow\mathcal H^{q+1}.
\]
Its image is annihilated by $G_+^b$, hence is contained in
$\Gamma_{G_+}(\mathcal H^{q+1})$.
Its filtration degrees are at least $r\geq r_0>t$, so this
composite is zero. Injectivity of the second arrow gives
$d'_r=0$ on $E_r'^{q,\bullet}$. Thus
\[
 E_{r+1}'^{q,\bullet}\cong E_r'^{q,\bullet}\cong\mathcal H^q.
\]
Since
\[
 \im\!\left(
 d'_r:E_r'^{q,p-r}\longrightarrow E_r'^{q+1,p}
 \right)=0
 \qquad(p\geq0),
\]
we also have
\[
 E_{r+1}'^{q+1,\bullet}
 \cong\ker\!\left(d'_r:E_r'^{q+1,\bullet}
                     \longrightarrow E_r'^{q+2,\bullet}\right)
 \hookrightarrow\mathcal H^{q+1}.
\]
The injection is the restriction of
$E_r'^{q+1,\bullet}\hookrightarrow\mathcal H^{q+1}$
to this kernel.
This completes the induction.

Choose an integer $r_1\geq r_0$ such that
\[
 r_1>\max\left\{
 \ar_L(B'^q;C^q),\,
 \ar_L(B'^{q+1};C^{q+1})
 \right\}.
\]
Such an integer exists because these Artin--Rees numbers are
finite. The first comparison in Step~2, applied to $C'^\bullet$,
gives
\[
 \mathcal H'^q\cong E_{r_1}'^{q,\bullet}.
\]
The preceding induction gives canonical isomorphisms
\[
 E_{s+1}'^{q,\bullet}\cong E_s'^{q,\bullet}
 \qquad(s\geq r_0).
\]
Composing them for $s=r_0,\ldots,r_1-1$, we obtain
\[
 E_{r_1}'^{q,\bullet}\cong E_{r_0}'^{q,\bullet}.
\]
Together with the comparisons at $r_0$ in Step~2, these yield
the graded isomorphism
\begin{equation}\label{eq:isolated-graded}
 \theta:\mathcal H'^q
 \xrightarrow{\ \sim\ }E_{r_0}'^{q,\bullet}
 =E_{r_0}^{q,\bullet}
 \xrightarrow{\ \sim\ }\mathcal H^q.
\end{equation}
The isomorphisms used here are induced by initial forms of
cycles, as in Step~2.

In particular, $[\mathcal H'^q]_p=0$ for $p\geq h$.
Thus $\mathcal F'^pH'^q=\mathcal F'^{p+1}H'^q$ for $p\geq h$,
and separatedness from Step~1 gives
\[
 \mathcal F'^hH'^q
 =\bigcap_{p\geq h}\mathcal F'^pH'^q=0.
\]
Together with Step~1, both filtrations therefore vanish
at step $h$.

\Needspace{8\baselineskip}
\step{4}\textit{Construction of the cohomology isomorphism by correcting cycles.}\par
\nopagebreak[4]\noindent
Put $u=\ar_L(B^{q+1};C^{q+1})\leq d$. The chosen bound gives
\[
 B-u\geq d+h+2-u\geq h+2.
\]
For a cycle $z'\in Z'^q$,
\[
 \delta^qz'=(\delta^q-\delta'^q)z'
       \in L^BC^{q+1}\cap B^{q+1}.
\]
Artin--Rees supplies $w\in L^{B-u}C^q$ such that
$\delta^qw=\delta^qz'$. We define
\[
 \Phi:H'^q\longrightarrow H^q,\qquad
 [z']\longmapsto[z'-w].
\]
The element $z'-w$ is a cycle. Two choices of $w$ differ
by a cycle in $L^{B-u}C^q$. Since $B-u\geq h+2$ and
$\mathcal F^hH^q=0$, this difference is a boundary.
Thus the resulting class is independent of the correction.
If $w_1,w_2$ correct $z'_1,z'_2$, then $w_1+w_2$ corrects
$z'_1+z'_2$; likewise, $aw_1$ corrects $az'_1$ for every
$a\in A$. Independence of the correction therefore gives
additivity and $A$-linearity.
If $z'=\delta'^{q-1}y$, then
\[
 z'-w-\delta^{q-1}y
   =(\delta'^{q-1}-\delta^{q-1})y-w
\]
is a cycle in $L^{B-u}C^q$, hence a boundary. Thus $\Phi$
is well defined on cohomology.

For $p\geq0$ and $z'\in Z'^q\cap L^pC^q$, the same
Artin--Rees calculation gives a correction satisfying
\[
 w\in L^{p+B-u}C^q\subseteq L^{p+1}C^q,\qquad
 \delta^qw=\delta^qz'.
\]
By independence of the correction, this computes the same
map $\Phi$. Since $z'-w\in Z^q\cap L^pC^q$, we have
$\Phi(\mathcal F'^pH'^q)\subseteq\mathcal F^pH^q$.
Moreover, $z'$ and $z'-w$ have the same initial form in
$L^pC^q/L^{p+1}C^q$.
By the description of $\theta$ in Step~3, these common
initial forms give
\[
 \gr\Phi=\theta.
\]
Thus $\gr\Phi$ is the isomorphism in
\eqref{eq:isolated-graded}.

\begin{samepage}
Both filtrations begin with the whole module and vanish
at step $h$. If $h=0$, both modules are zero.
Otherwise, for $0\leq p<h$, the restrictions of $\Phi$ and
the induced quotient map give a commutative diagram with exact rows:
\[
\begin{tikzcd}[column sep=small,row sep=large]
 0 \arrow[r]
 & \mathcal F'^{p+1}H'^q \arrow[r] \arrow[d,"\Phi"']
 & \mathcal F'^pH'^q \arrow[r] \arrow[d,"\Phi"]
 & {[\mathcal H'^q]_p} \arrow[r] \arrow[d,"\theta_p"]
 & 0 \\
 0 \arrow[r]
 & \mathcal F^{p+1}H^q \arrow[r]
 & \mathcal F^pH^q \arrow[r]
 & {[\mathcal H^q]_p} \arrow[r]
 & 0.
\end{tikzcd}
\]
The right-hand map $\theta_p=[\theta]_p=[\gr\Phi]_p$ is an
isomorphism by \eqref{eq:isolated-graded}.
Starting from $\mathcal F'^hH'^q=\mathcal F^hH^q=0$, we proceed
by descending induction on $p=h-1,\ldots,0$.
At each step, the left-hand map is an isomorphism by the induction
hypothesis. The short five lemma therefore shows that the middle
map is an isomorphism. At $p=0$, this proves that
$\Phi:H'^q\to H^q$ is an isomorphism.\qedhere
\end{samepage}
\end{proof}

\begin{proof}[Proof of Theorem~\ref{thm:main-koszul}]
Put $\boldsymbol x=(x_1,\ldots,x_r)$ and
$K_\bullet=K_\bullet(\boldsymbol x;M)$, with differentials
$\partial_j:K_j\to K_{j-1}$. Filter regularity implies that,
after localization at any prime $\mathfrak p\ne\mm$, each $x_j$
acts injectively on the corresponding quotient
$(M/(x_1,\ldots,x_{j-1})M)_{\mathfrak p}$.
The localized Koszul complex is therefore exact in positive degrees.
Thus every finite module $H_i(K_\bullet)$, $i\geq1$, is supported
at $\mm$ and has finite length.

Regard $K_\bullet$ as a bounded cochain complex by setting
\[
 C^q=K_{-q},\qquad \delta^q=\partial_{-q}
 \qquad(q\in\mathbb Z).
\]
For each $1\leq i\leq r$, apply
Proposition~\ref{prop:isolated-cohomology} with $A=R$, $L=\mm$, and
$q=-i$. Its annihilation hypothesis holds because
\[
 H^{-i}(C^\bullet)=H_i(K_\bullet),\qquad
 a_{\mm}(H_i(K_\bullet))<\infty.
\]
Let $N_i$ be the exponent supplied by the proposition, and set
$N=\max\{N_1,\ldots,N_r\}$.

Given $\varepsilon_1,\ldots,\varepsilon_r\in\mm^N$, put
$\boldsymbol x'=(x_1+\varepsilon_1,\ldots,x_r+\varepsilon_r)$ and
$K'_\bullet=K_\bullet(\boldsymbol x';M)$, with differentials
$\partial'_j$. The two Koszul complexes have the same terms
$K_j=M^{\binom rj}$ for $0\leq j\leq r$.
The formula for the Koszul differential gives
\[
 (\partial'_j-\partial_j)(K_j)\subseteq\mm^N K_{j-1}
 \qquad(1\leq j\leq r).
\]
Consequently the associated cochain complex $C'^q=K'_{-q}$
satisfies the required congruences at every precision $N_i$.
The proposition yields
\[
 H_i(\boldsymbol x';M)
 =H^{-i}(C'^\bullet)
 \cong H^{-i}(C^\bullet)
 =H_i(\boldsymbol x;M)
 \qquad(1\leq i\leq r).
\]
For $i>r$, both homology modules are zero.
\end{proof}

We now turn to local cohomology. The next theorem proves
Theorem~\ref{thm:main-local} and
gives an explicit exponent. Degrees above the dimension $e$
of the chosen regular local cover have zero local cohomology
for both quotients, so only $0\leq i\leq e$ need be considered.

\begin{theorem}
\label{thm:local-single}
Let $x_1,\ldots,x_r$ be a $J$-filter regular sequence on $M$,
where $r\geq1$, and set $Q=M/(x_1,\ldots,x_r)M$.
Define $a_j,c_j$ by \eqref{eq:sequence-data}.
Fix a surjection $\pi:(S,\mathfrak n)\twoheadrightarrow\widehat R$
from a complete regular local ring of dimension $e$, set
$L=\pi^{-1}(J\widehat R)$, and fix a minimal free
$S$-resolution $F_\bullet$ of $\widehat Q$.
Put
\[
 C^\bullet=\Hom_S(F_\bullet,S),\quad
 Z^j=\ker\delta^j,\quad B^j=\im\delta^{j-1}\quad(j\in\mathbb Z).
\]
For each integer $i$ with $0\leq i\leq e$ and
$a_J(H_{\mm}^i(Q))<\infty$, put
\[
 b_i=a_J(H_{\mm}^i(Q)),\qquad q=e-i,
\]
and define
\[
 s_i=\ar_L(Z^q;C^q),\qquad
 d_i=\max_{j=q,q+1,q+2}\ar_L(B^j;C^j).
\]
For the induced filtrations and $G=\gr_L(S)$ as in
Proposition~\ref{prop:isolated-cohomology}, choose an integer $t_i\geq0$ with
\[
 [\Gamma_{G_+}(\gr_{\mathcal F}H^{q+1}(C^\bullet))]_p=0
 \qquad(p\geq t_i).
\]
Set
\[
 B_i=2+\max\{b_i+s_i+d_i,t_i\},\qquad
 N_i=\max\left\{\sum_{j=1}^r a_j+B_i,c_1+1,\ldots,c_r+1\right\}.
\]
Then, for every $\varepsilon_1,\ldots,\varepsilon_r\in J^{N_i}$,
\[
 H_{\mm}^i\bigl(M/(x_1+\varepsilon_1,\ldots,
                         x_r+\varepsilon_r)M\bigr)
 \cong H_{\mm}^i(Q)
\]
as $R$-modules. There are no assumptions on
$H_{\mm}^j(Q)$ for $j\ne i$.
\end{theorem}

\begin{proof}
If $M=0$, the assertion is immediate. Assume $M\ne0$.

Completion is faithfully flat. The finite colon modules defining
$a_j$ commute with completion, as do the intersections defining
$c_j$. Faithful flatness also detects their annihilation and
intersection equalities. Thus the numbers $a_j,c_j$ are unchanged
on $\widehat M$.

Choose lifts of $x_j$ in $\mathfrak n$. On $\widehat M$ and
its quotients, the action of $L=\pi^{-1}(J\widehat R)$ agrees
with that of $J\widehat R$. Consequently the lifted sequence
is $L$-filter regular on the finite $S$-module $\widehat M$,
with the same colon Loewy lengths and prefix Artin--Rees numbers.
Each $\varepsilon_j\in J^{N_i}$ has a lift in $L^{N_i}$.

Apply Theorem~\ref{thm:main}(i) with
$(R,J,M)=(S,L,\widehat M)$ and $b=B_i$,
using the exponent \eqref{eq:sequence-bound}.
It provides a minimal free resolution $F'_\bullet$ of
$\widehat Q'$ on the same free modules as $F_\bullet$, with
all differential differences in $L^{B_i}$. Both resolutions
are zero above $e$, since $S$ is regular. Their dual complexes
\[
 C^\bullet=\Hom_S(F_\bullet,S),\qquad
 C'^\bullet=\Hom_S(F'_\bullet,S)
\]
therefore satisfy the hypotheses on the terms and differentials
in Proposition~\ref{prop:isolated-cohomology}.

Write $D_S(-)=\Hom_S(-,E_S(S/\mathfrak n))$.
The Artinian modules $H_{\mm}^i(Q)$ and $H_{\mm}^i(Q')$ carry
their canonical $\widehat R$-module structures. Flat base change,
together with the fact that completion does not change an
$\mm$-torsion module, identifies them with the local cohomology
modules of $\widehat Q$ and $\widehat Q'$, respectively.
Local duality over the complete regular local ring $S$
\cite[Theorem 3.5.8]{BH}, whose canonical module is $S$, gives
\[
 H^q(C^\bullet)\cong D_S(H_{\mm}^i(Q)),\qquad
 H^q(C'^\bullet)\cong D_S(H_{\mm}^i(Q')).
\]
Matlis duality preserves annihilators, so
$a_L(H^q(C^\bullet))=b_i$.
The exponent $B_i$ is the one in
Proposition~\ref{prop:isolated-cohomology}; hence
\[
 H^q(C'^\bullet)\cong H^q(C^\bullet).
\]
Matlis biduality for Artinian modules over the complete ring
$S$ \cite[Theorem 3.2.13]{BH} turns the preceding isomorphism into
$H_{\mm}^i(Q')\cong H_{\mm}^i(Q)$.
It is $S$-linear and both modules are annihilated by
$\ker\pi$, so it is $\widehat R$-linear and therefore $R$-linear.
\end{proof}

\begin{remark}
Theorem~\ref{thm:local-single} treats $J$-filter regular sequences
on finite modules and permits finite $J$-Loewy length when
$J$ is a proper subideal of $\mm$.

For any finite set of degrees satisfying its annihilation
hypothesis, Theorem~\ref{thm:local-single} gives simultaneous
isomorphisms by taking the maximum of their exponents $N_i$.
No conditions at intervening degrees are needed.
The bound retains the numbers $s_i,d_i,t_i$ from the chosen
dual resolution; it is not asserted to be optimal.
\end{remark}

\section{Examples and comparisons}

\begin{example}
\label{ex:loewy}
Fix $n\geq1$ and take
\[
 R=k[[u,v]],\quad x=u,\quad x'=u+v^n,\quad
 E_n=R/(u,v^{n+1}).
\]
The module $E_n$ has Loewy length $n+1$.
Since $u,v^{n+1}$ is an $R$-regular sequence, its Koszul complex
resolves $E_n$. The top cohomology after applying $\Hom_R(-,V)$
is $V/(u,v^{n+1})V$. Therefore
\[
 \Ext_R^2(E_n,R/(u))\cong R/(u,v^{n+1}),\qquad
 \Ext_R^2(E_n,R/(u+v^n))\cong R/(u,v^n).
\]
Their lengths are $n+1$ and $n$, respectively. Given any proposed
exponent independent of all finite Loewy lengths, one may choose $n$
at least that large and obtain a counterexample.

The minimal resolutions of these two quotients also fail to be
isomorphic modulo $\mm^{n+1}$. Their degree-zero homology modules
over $R/\mm^{n+1}$ have distinct annihilator ideals, namely the
images of $(u)$ and $(u+v^n)$.
\end{example}

\begin{example}
\label{ex:linearity}
Over $R=k[[u,v]]$, let $U=R/(u)$ and $V=R/(u^2)$.
Both have minimal resolutions $0\to R\to R\to0$, and hence
Betti numbers $(1,1,0,\ldots)$.
Their Bass numbers are $(0,1,1,0,\ldots)$: the Koszul cochain
complex on $u,v$ has zero cohomology in degree zero, and
one-dimensional cohomology in degrees one and two in either case.
For example, first quotient by the regular element $v$ and then
compute the kernel and cokernel of multiplication by $u$ on
$k[[u]]/(u^a)$, for $a=1,2$.

\enlargethispage{2\baselineskip}
The linear differentials, however, are $u^*$ for $U$ and zero for
$V$. Multiplication by $u^*$ is injective on $k[u^*,v^*]$, while
the zero differential has nonzero homology in degree one. Hence
\[
 \ld_RU=0,\qquad \ld_RV=1.
\]
This distinguishes the information carried by the invariants; it
does not give a counterexample to stability under sufficiently small
perturbations.
\end{example}

\begin{example}[Perturbing every differential of an infinite resolution]
\label{ex:infinite-pd}
Let
\[
 R=k[[u,v,w]]/(uv),\qquad \mm=(u,v,w),\qquad
 M=R/(u),\qquad J=\mm.
\]
The element $x=w$ is regular on $M\cong k[[v,w]]$. Thus
$a_{\mm}(0:_M w)=0$. For $s\geq1$,
\[
 wM\cap\mm^sM=\mm^{s-1}wM,
\]
and $wM\ne\mm wM$, so $\ar_{\mm}(wM;M)=1$.
The exponent in \eqref{eq:sequence-bound} is therefore
$N=\max\{b,2\}$ at precision $b\geq1$.

For $n\geq2$, set $x_n=w+v^n$ and
\[
 Q=M/wM=R/(u,w),\qquad
 Q_n=M/x_nM=R/(u,w+v^n).
\]
A minimal free resolution $P_\bullet$ of $M$ has $P_i=R$
for all $i\geq0$, with differential given by multiplication by
\[
 a_i=\begin{cases}u,&i\text{ odd},\\v,&i\text{ even}\end{cases}
 \qquad(i\geq1).
\]
Indeed, $0:_R u=(v)$ and $0:_R v=(u)$.
Multiplication by $x_n$ on $P_\bullet$ lifts the injective map
$x_n:M\to M$. Its mapping cone therefore resolves $Q_n$.
The cone is minimal and has terms $F_0=R$ and $F_i=R^2$
for $i\geq1$, with differentials
\[
 d_1^{(n)}=\begin{pmatrix}u&x_n\end{pmatrix},\qquad
 d_i^{(n)}=
 \begin{pmatrix}a_i&x_n\\0&-a_{i-1}\end{pmatrix}
 \quad(i\geq2).
\]
Replacing $x_n$ by $w$ gives a minimal resolution $(F_\bullet,d)$
of $Q$. In these bases,
\[
 d_1^{(n)}-d_1=\begin{pmatrix}0&v^n\end{pmatrix},\qquad
 d_i^{(n)}-d_i=\begin{pmatrix}0&v^n\\0&0\end{pmatrix}
 \quad(i\geq2).
\]
Thus the perturbation occurs in every differential, and all
differences lie in $\mm^n$ simultaneously. Both resolutions
are infinite and minimal, so
$\pd_RQ=\pd_RQ_n=\infty$.
The annihilator ideals $(u,w)$ and $(u,w+v^n)$ are distinct;
hence $Q\not\cong Q_n$ as $R$-modules.
For $n\geq\max\{b,2\}$, Theorem~\ref{thm:main} and
Corollary~\ref{cor:syzygies} nevertheless compare all their
Tor and Ext modules in both positions with every coefficient
module annihilated by $\mm^b$.
\end{example}

\begin{example}
\label{ex:local-failure}
Fix $n\geq1$ and let $R=k[[u,v]]$, $Q=R/(u)$, and
$Q_n'=R/(u+v^n)$.
Under $Q\cong k[[v]]$, one has
\[
 H_{\mm}^1(Q)\cong k((v))/k[[v]].
\]
This module is faithful over $k[[v]]$: a nonzero series of order
$s$ does not annihilate the class of $v^{-s-1}$. Thus its
annihilator over $R$ is $(u)$. The same calculation for $Q_n'$,
where $u$ acts as $-v^n$, gives
\[
 \Ann_R H_{\mm}^1(Q_n')=(u+v^n).
\]
The annihilators differ, so these local cohomology modules are not
isomorphic as $R$-modules, although the perturbation order $n$
can be arbitrarily large.

In particular, the formula
$H_{\mm}^i(Q)=\varinjlim_t\Ext_R^i(R/\mm^t,Q)$ does not by itself
extend Theorem~\ref{thm:main} to all local cohomology. Its exponent
depends on $t$, and compatible isomorphisms for this direct system
have not been constructed.
Theorem~\ref{thm:local-single} instead uses local duality and
Proposition~\ref{prop:isolated-cohomology} to compare the cohomology
of finite dual free complexes under the stated annihilation
hypothesis.
\end{example}

For the next two examples, recall that the idealization $A\ltimes V$
of an $A$-module $V$ is the ring with underlying module $A\oplus V$
and multiplication
\[
 (a,v)(a',v')=(aa',av'+a'v).
\]
If $(A,\mathfrak n)$ is Noetherian local and $V$ is finite,
then $A\ltimes V$ is Noetherian local with maximal ideal
$\mathfrak n\oplus V$, and $(0\oplus V)^2=0$.

\begin{example}[Stability in one local cohomological degree]
\label{ex:local-single}
Let
\[
 A=k[[u,v,w,z]],\qquad \mathfrak n=(u,v,w,z),\qquad
 V=A/\mathfrak n^2,
\]
and put
\[
 U=\Omega_2^A V\oplus A/(u,v,w),\qquad
 T=A\ltimes U,\qquad R=T[[t]].
\]
Take $M=R$, $J=\mm_R$, and $x_1=t$. The element $t$ is
$R$-regular and $Q=R/(t)=T$.
Writing $K=\mathfrak n^2$, the exact sequences
\[
 0\longrightarrow K\longrightarrow A\longrightarrow V\longrightarrow0,
 \qquad
 0\longrightarrow\Omega_2^A V\longrightarrow F_1
       \longrightarrow K\longrightarrow0,
\]
where $F_1$ is finite free, give
\[
 H_{\mathfrak n}^1(K)\cong V,\qquad
 H_{\mathfrak n}^1(\Omega_2^A V)=0,\qquad
 H_{\mathfrak n}^2(\Omega_2^A V)\cong V.
\]
Here we use $\depth A=4$ and the finite length of $V$.
Since $\sqrt{\mathfrak nT}=\mathfrak m_T$, the decomposition
$T=A\oplus U$ as an $A$-module consequently yields
\[
 H_{\mm_R}^2(Q)\cong V\ne0,\qquad
 H_{\mm_R}^1(Q)\cong k((z))/k[[z]].
\]
These are $R$-linear isomorphisms when the right-hand modules
are viewed through $R\twoheadrightarrow T\twoheadrightarrow A$.
Indeed, $t$ annihilates $Q$, and multiplication by $0\oplus U$
on $T=A\oplus U$, as an $A$-linear map, factors through its $A$-summand, whose local
cohomology vanishes in degrees one and two.
Thus $a_{\mm_R}(H_{\mm_R}^2(Q))=2$, whereas
$H_{\mm_R}^1(Q)$ has infinite length.
Theorem~\ref{thm:main-local} gives an integer $N$ such that
\[
 H_{\mm_R}^2(R/(t+\varepsilon))\cong V
 \qquad(\varepsilon\in\mm_R^N).
\]
This is a nonzero instance of stability in degree two without
finite length in all lower degrees.
\end{example}

\begin{example}[Koszul homology with nontrivial maximal ideal action]
\label{ex:koszul-modules}
Let
\[
 A=k[[x,y,z]],\qquad \mathfrak n=(x,y,z),\qquad
 V=A/(x,y,z^2),\qquad R=A\ltimes V,
\]
and write $\mm=\mathfrak n\oplus V$.
The pair $f_1=(x,0)$, $f_2=(y,0)$ is filter regular on $R$:
the two colon modules $0:_R f_1$ and
$(f_1R:_R f_2)/f_1R$ are both isomorphic to $V$.
As a complex of $A$-modules,
\[
 K_\bullet(f_1,f_2;R)
 =K_\bullet(x,y;A)\oplus K_\bullet(x,y;V).
\]
The first summand is exact in positive degrees, and the second
has zero differential. Hence
\[
 H_1(f_1,f_2;R)\cong V^{\oplus2},\qquad
 H_2(f_1,f_2;R)\cong V.
\]
These isomorphisms are $R$-linear: every positive homology class
has a representative in the $V$-summand, so $0\oplus V$
annihilates it. Since $zV\ne0$ and $z^2V=0$, the maximal ideal
acts nontrivially on both modules. Equality of their lengths
alone would not determine these module structures.
Meanwhile, $H_0(f_1,f_2;R)\cong A/(x,y)\oplus V$ as an
$A$-module and has infinite length.

In this example the exponent $N=2$ suffices and is optimal.
To see this, let $\varepsilon_1,\varepsilon_2\in\mm^2$ and write
$f_j'=f_j+\varepsilon_j=(g_j,\eta_j)$ for $j=1,2$.
Since $\mm^2=\mathfrak n^2\oplus\mathfrak nV$, one has
$g_1-x,g_2-y\in\mathfrak n^2$.
Thus $g_1,g_2$ form an $A$-regular sequence, and
$g_1V=g_2V=0$ because $xV=yV=\mathfrak n^2V=0$.
Put $\boldsymbol f'=(f_1',f_2')$ and $\boldsymbol g=(g_1,g_2)$.
Identify $V$ with $0\oplus V\subseteq R$, and view $A$ as an
$R$-module via $R\twoheadrightarrow A$.
The exact sequence $0\to V\to R\to A\to0$ induces
\[
 0\longrightarrow K_\bullet(\boldsymbol f';V)
 \longrightarrow K_\bullet(\boldsymbol f';R)
 \longrightarrow K_\bullet(\boldsymbol g;A)
 \longrightarrow0.
\]
The first complex has zero differential, and the last is exact
in positive degrees. The homology exact sequence therefore gives
$R$-linear isomorphisms
\[
 H_1(f_1',f_2';R)\cong V^{\oplus2},\qquad
 H_2(f_1',f_2';R)\cong V.
\]
The exponent $N=1$ does not suffice: taking
$\varepsilon_j=-f_j\in\mm$ for $j=1,2$ gives
$H_1(0,0;R)=R^{\oplus2}$ and $H_2(0,0;R)=R$,
both of infinite length.
\end{example}

\begin{samepage}
\begin{remark}
\label{rem:earlier-bounds}
For $M=R$, the exponent in \cite[Theorem 3.5]{QT} is
\[
 \max\left\{\sum_{j=1}^r2^{j-1}a_j,c_1,\ldots,c_r\right\}+1.
\]
Corollary~\ref{cor:initial-colon} replaces the weighted sum by
$a_1+\cdots+a_r$ and also preserves all prefix colon modules.
The exponent in \cite[Theorem~3.6]{Trung} has the same weighted maximum followed
by $+2$; it dominates our bound in Corollary~\ref{cor:linearity}.
If every $a_j=a>0$, the old Loewy contribution is $(2^r-1)a$,
whereas the present one is $ra$. If $\max_j c_j$ dominates both
sums, the exponents for initial submodules coincide.

Tan \cite{Tan} also obtains colon-module invariance and removes
exponential weights, using equivalence of extensions.
His pair comparison, iterated along the sequence, also yields
isomorphisms of all prefix colon modules at his perturbation bound.
In the notation of Proposition~\ref{prop:pair-rigidity}, our pair
bound is $\max\{u+v,c,d\}+1$, compared with
$\max\{u+2v,c,d\}+1$ in \cite[Proposition 3.3]{Tan}.
The former is no larger, with equality possible when an
Artin--Rees number dominates both Loewy contributions.
\end{remark}
\end{samepage}

Duarte \cite[Theorem 3.6]{DuarteBetti} approximates a prescribed
finite segment of a minimal resolution under Hilbert-function-preserving
perturbations of ideals, with a bound depending on the segment.
For quotients by filter regular sequences, Theorem~\ref{thm:main}
gives one exponent for the entire resolution, including the infinite case.

% Keep the author affiliation on the final reference page.
\enlargethispage{2\baselineskip}

\end{document}